\documentclass[12pt,reqno]{amsart}
\usepackage{fullpage}
\usepackage{times}
\usepackage{colonequals}
\usepackage{amsmath,amssymb,amsthm,url}
\usepackage[dvipsnames]{xcolor}  
\usepackage[utf8]{inputenc}
\usepackage[english]{babel}
\usepackage[alphabetic]{amsrefs}
\usepackage{bbm}
\usepackage{enumerate}
\usepackage{tikz}
\usetikzlibrary{arrows.meta}
\usetikzlibrary{decorations.markings} 
\usepackage{circuitikz} 
\usepackage{graphicx}
\usepackage{mathrsfs}
\usepackage[colorlinks=true, pdfstartview=FitH, linkcolor=blue, citecolor=blue, urlcolor=blue]{hyperref}

\AtBeginDocument{\def\MR#1{}}

\allowdisplaybreaks

\DeclareFontEncoding{FML}{}{}
\DeclareFontSubstitution{FML}{futm}{m}{it}

\DeclareSymbolFont{fourierletters}{FML}{futmi}{m}{it}
\DeclareMathSymbol{\fourierpsi}{\mathord}{fourierletters}{"20}

\newtheorem{thm}{Theorem}[section]
\newtheorem{lem}[thm]{Lemma}
\newtheorem{prop}[thm]{Proposition}
\newtheorem{cor}[thm]{Corollary}

\theoremstyle{definition}
\newtheorem{defn}[thm]{Definition}
\newtheorem{question}[thm]{Question}

\newtheorem{rmk}[thm]{Remark}
\newtheorem{ex}[thm]{Example}

\numberwithin{equation}{section}
\numberwithin{figure}{section}

\newcommand{\Zp}{\mathbb{Z}^+}
\newcommand{\Z}{\mathbb{Z}}
\newcommand{\Ir}{\mathcal{I}_r}

\newcommand{\I}{\mathcal{I}}
\newcommand{\Ind}{\operatorname{Ind}}
\newcommand{\ind}[1]{\operatorname{ind}_{#1}}
\newcommand{\diffdeg}{\operatorname{diff}} 
\newcommand{\din}[1]{d^-_{#1}}
\newcommand{\dout}[1]{d^+_{#1}}

\newcommand{\incoming}[1]{i(#1)}
\newcommand{\outgoing}[1]{o(#1)}

\tikzstyle{dot}=[circle, fill, inner sep=1.5pt]

\tikzset{
  mid arrow/.style={
    -, 
    postaction={
      decorate,
      decoration={
        markings,
        mark=at position 0.5 with {\arrow[scale=2]{>}}
      }
    }
  },
  mid arrow reversed/.style={
    -, 
    postaction={
      decorate,
      decoration={
        markings,
        mark=at position 0.5 with {\arrow[scale=2]{<}}
      }
    }
  }
}

\newcommand{\asc}{\operatorname{asc}}

\newcommand{\G}{\overrightarrow{G}}

\newcommand{\QSym}{\operatorname{QSym}}
\newcommand{\Sym}{\operatorname{Sym}}
\newcommand{\cqfh}[1]{X_{#1}( \mathbf{x}, q)}
\newcommand{\cqf}{\cqfh{\G}}
\newcommand{\Cond}{\operatorname{Cond}}

\newcommand{\pg}{P(\G)}
\newcommand{\strictppe}[1]{\overline{K}_{#1} (\mathbf{x})}
\newcommand{\strictk}{\strictppe{\pg}}
\newcommand{\strictkp}{\strictppe{P}}
\newcommand{\weakk}{K_P (\mathbf{x})}
\newcommand{\Ga}{\G_a}

\newcommand{\maxsources}{\operatorname{maxsources}}
\newcommand{\maxsinks}{\operatorname{maxsinks}}

\usepackage[normalem]{ulem} 

\title[Symmetry of the CQF]{Symmetry of the chromatic quasisymmetric function for oriented graphs II: necessary conditions}

\author{Shamil Asgarli}
\address{Department of Mathematics \& Computer Science \\ Santa Clara University \\ Santa Clara, CA 95053, USA}
\email{sasgarli@scu.edu}

\author{Jinting Liang}
\address{Department of Mathematics \\ University of British Columbia \\ Vancouver, BC V6T 1Z2, Canada}
\email{liangj@math.ubc.ca}

\author{Peter R.~W.~McNamara}
\address{Department of Mathematics \& Statistics \\ Bucknell University \\ Lewisburg, PA 17837, USA} 
\email{peter.mcnamara@bucknell.edu}

\author{Stephanie van Willigenburg}
\address{Department of Mathematics \\ University of British Columbia \\ Vancouver, BC V6T 1Z2, Canada}
\email{steph@math.ubc.ca}

\author{Tamsen Whitehead McGinley}
\address{Department of Mathematics \& Computer Science \\ Santa Clara University \\ Santa Clara, CA 95053, USA}
\email{tmcginley@scu.edu}


\begin{document}

\begin{abstract} A decade ago,  Shareshian--Wachs and Ellzey introduced the chromatic quasisymmetric function (CQF) of an oriented graph $\overrightarrow{G}$. In the acyclic case, Gillespie, Pappe, and Salois proved that every connected graph with a symmetric CQF contains a directed Hamiltonian path, but little was known in the general case. We build on their results by deriving several necessary conditions for symmetry that apply to arbitrary connected oriented graphs, whether acyclic or not. For instance, we show that every connected graph with a symmetric CQF has an even number of induced claws, and has at most one source and one sink.
\end{abstract} 

\maketitle

\tableofcontents

\section{Introduction}\label{sec:intro}

When OpenAI proposed a proof of the Shareshian--Wachs conjecture as one of its almost 400 claimed problem resolutions \cite{OpenAI26}, some were concerned that it was the end of the story. However, there are many more chapters for the object of the conjecture---the chromatic quasisymmetric function. Shareshian and Wachs introduced this function in 2016 \cite{SW16} as a quasisymmetric refinement of the chromatic symmetric function of Stanley from 1995 \cite{Stan95}, with the goal of resolving the famed Stanley--Stembridge conjecture from 1993 \cite{StanStem}. This latter conjecture essentially conjectures that the chromatic symmetric function of a unit interval graph is \emph{$e$-positive}, that is, a positive linear combination of elementary symmetric functions.

As a first necessary step towards proving this, Shareshian and Wachs proved that the chromatic quasisymmetric function of any naturally labeled unit interval graph is symmetric \cite{SW16}, and showed that if one could prove that the chromatic quasisymmetric function of a naturally labeled unit interval graph is $e$-positive, then this would immediately imply the Stanley--Stembridge conjecture. Over the next 10 years the study of the chromatic quasisymmetric functions led to the proof of special cases of the Shareshian--Wachs conjecture, for example \cites{ChoHuh, HuhNamYoo}, connections to Hessenberg varieties \cites{SW12, G16, BC18, MM, CHL20} and generalizations to oriented graphs \cites{Ell17, AP18, GPS24, AAESvWW25}, important because every labeled graph can naturally be associated with an acyclic oriented graph and so all results concerning oriented graphs immediately yield results for the classical case. Most notably, the chromatic quasisymmetric function was crucial to each of the eventual proofs of the Stanley--Stembridge conjecture \cites{H24, Gr+25, Vai26}, although fascinatingly none of these proofs relied on proving the Shareshian--Wachs conjecture.

Despite these two conjectures being closed, many more avenues remain open, including returning to the first step of Shareshian and Wachs by classifying which labeled graphs have a symmetric chromatic quasisymmetric function, which in turn is a special case of classifying which oriented graphs have a symmetric chromatic quasisymmetric function. It is this latter question we pursue, and in doing so also obtain new results for the former.

We begin by defining quasisymmetric, and then symmetric, functions before turning our attention to chromatic quasisymmetric functions. Let $\QSym$ denote the ring of quasisymmetric functions over $\mathbb{Q}$ in commuting variables $\mathbf{x}=(x_1,x_2,\dots)$. For a composition $\alpha=(\alpha_1,\ldots,\alpha_\ell)$, the \emph{monomial quasisymmetric function} is
\[
M_\alpha \;=\; \sum_{1\le i_1<\cdots<i_\ell} x_{i_1}^{\alpha_1}\cdots x_{i_\ell}^{\alpha_\ell}.
\]

The set $\{M_\alpha\}_{\alpha}$ is a basis of $\QSym$. The subring $\Sym\subseteq\QSym$ consists of those elements invariant under permuting the variables, and is spanned by all monomial symmetric functions, where, for a partition $\lambda = (\lambda_1,\ldots,\lambda_\ell)$, the \emph{monomial symmetric function} is 
\[
m_\lambda = \sum _\alpha M_\alpha,
\]
and the sum is over all $\alpha$ that have the same multiset of parts as $\lambda$. A quasisymmetric function lies in $\Sym$ if and only if the coefficient of $M_\alpha$ depends only on the underlying partition obtained by rearranging the parts of $\alpha$. We use this criterion repeatedly.

Throughout this paper, $\G=(V, E)$ denotes an oriented graph of order $n$. A coloring $\kappa\colon V\to\Zp$ is \emph{proper} if adjacent vertices are always assigned distinct colors.  
For such $\kappa$, define the \emph{ascent} statistic by
\[
\asc(\kappa)\colonequals |\{(u,v)\in E : \kappa(u)<\kappa(v)\}|.
\]

Our main object of study is the \emph{chromatic quasisymmetric function (CQF)} of $\G$, introduced by Shareshian and Wachs \cite{SW16} for acyclic orientations and extended by Ellzey \cite{Ell17} to arbitrary digraphs (including those with directed $2$-cycles). It is defined by
\[
 \cqf \, \colonequals \, \sum_{\kappa} q^{\asc(\kappa)} \prod_{v\in V} x_{\kappa(v)},
\]
where the sum is over all proper colorings of $\G$. At $q=1$, the CQF specializes to Stanley's chromatic symmetric function \cite{Stan95}, and the orientation is forgotten. For general $q$, the ascent statistic keeps track of how a coloring interacts with the orientation.  Throughout,  we restrict our attention to proper colorings of oriented graphs, i.e., digraphs with no $2$-cycles, and so will often omit the terms ``proper'' and  ``oriented,'' respectively.

For a coloring $\kappa$ and $i\in\Zp$, we write $c_i(\kappa)$ for the number of vertices colored $i$. The finite sequence $\bigl(c_1(\kappa),c_2(\kappa),\dots,c_t(\kappa)\bigr)$, where $t=\max\{\kappa(v):v\in V\}$, is called the \emph{content} of $\kappa$.   Note that $\kappa$ contributes to $M_\alpha$ if and only if its content with any $0$s removed equals $\alpha$.  Therefore, we can restrict our attention to those colorings contributing to the natural leading term of $M_\alpha$, that is, all colorings with content $(\alpha_1,\ldots,\alpha_\ell)$. Hence from now on we only consider content that is a composition of $n$, that is, every $c_i(\kappa)>0$.

\begin{ex}\label{ex:intro:incoming-triple-cqf}
Let $\G$ be the graph $u\leftarrow v\rightarrow w$. Colorings using all three colors $\{1,2,3\}$ contribute $2(1+q+q^2)M_{(1,1,1)}$. If using only colors $\{1,2\}$, properness forces $u$ and $w$ to receive the same color. Therefore,
\[
\cqf =
2(1+q+q^2)M_{(1,1,1)}
+M_{(2,1)}
+q^2 M_{(1,2)}.
\]
\end{ex}

As its name suggests, we have $\cqf \in \QSym[q]$ for every $\G$, meaning it is a polynomial in $q$ with coefficients that are quasisymmetric functions in $\mathbf{x}$.

\begin{defn}
We call an oriented graph $\G$ \emph{symmetric} if $X_{\G}(\mathbf{x},q)\in \Sym[q]$, meaning its coefficients are symmetric functions. 
\end{defn}

We note that when we call a graph ``symmetric'' we are always referring to the symmetry of the associated quasisymmetric function, and that we call a graph ``nonsymmetric'' instead of ``asymmetric'' to emphasize the distinction with ``symmetric.'' In particular, the graph in Example~\ref{ex:intro:incoming-triple-cqf} is nonsymmetric. This usage of ``symmetric'' differs from the standard notion of symmetry for graphs involving
automorphisms (for example, arc-transitive or vertex-transitive graphs).

Gillespie--Pappe--Salois (GPS)~\cite{GPS24} proved that a connected acyclic symmetric graph has a unique source, a unique sink, and a directed Hamiltonian path. These source and sink conclusions fail once directed cycles are allowed: by Proposition~\ref{prop:ellzey} below, a directed cycle is symmetric but has neither a source nor a sink, while a tournament obtained by adjoining a source to a directed $3$-cycle is symmetric with one source and no sink.  A graph consisting of three or more directed cycles meeting only at a single common vertex is symmetric \cite{As+26a} but does not have a directed Hamiltonian path. It is therefore natural to pursue two objectives: finding necessary conditions for symmetry that continue to hold in the presence of directed cycles and strengthening the known results in the acyclic case. Our main results address both goals.  This is a companion paper to \cite{As+26a}, where we exhibit several families of symmetric graphs.

Some of our results will be stated only for connected graphs where ``connected'' stands for ``weakly connected,'' meaning that the underlying undirected graph is connected.  We lose no generality by restricting to connected graphs since a graph is symmetric if and only if its connected components are, as explained in \cite{As+26a} using results from \cite{GPS24}.

\begin{defn}\label{defn:triples}
An induced subgraph of $\G$ of the form $u \leftarrow v \rightarrow w$  (resp.\ $u \rightarrow v \leftarrow w$) is an \emph{outgoing triple} (resp.\ \emph{incoming triple}). In both cases, the triple is \emph{centered} at $v$.
\end{defn}

We saw in Example~\ref{ex:intro:incoming-triple-cqf} that an outgoing triple is nonsymmetric, and a similar calculation shows the nonsymmetry of an incoming triple.  Since these triples are the smallest nonsymmetric graphs, it seems reasonable that they would play a role in conditions for symmetry.  We begin with a useful sufficient condition.

\begin{prop}[{\cite{Ell17}*{Theorem~5.5}}]\label{prop:ellzey}
If a graph $\G$ has no outgoing triples and no incoming triples, then $\G$ is symmetric.
\end{prop}

The ``induced'' condition for outgoing and incoming triples is key. For example, any tournament has no outgoing or incoming  triples, so it is symmetric by Ellzey's criterion. Our first theorem shows that the two types of triples must occur equally often in every symmetric graph.

\begin{thm}\label{thm:intro:triples}
A symmetric graph $\G$ has an equal number of outgoing and incoming triples. 
\end{thm}

We refer to this result as the ``triples equality.''  More generally, Theorem~\ref{thm:stars} gives a relation among induced \emph{$(i,j)$-stars}, namely, induced copies of $K_{1,i+j}$ in which $i$ edges are directed away from the center and $j$ edges are directed toward it. We also develop equivalent conditions coming from degree sums over independent sets. 

We use the term \emph{claw} for an arbitrarily oriented copy of $K_{1,3}$. As a special case of these results, we obtain the following.

\begin{thm}\label{thm:intro:claws}
A symmetric graph $\G$ has an even number of induced claws.
\end{thm}

These restrictions apply in the presence of directed cycles and also give new obstructions in the acyclic case beyond the conditions established in~\cite{GPS24} (see Example~\ref{ex:refined-passthrough}).

The triples equality and the more general star equalities work by equating the coefficients of particular $M_\alpha$ and $M_\beta$, where $\beta$ has the same multiset of parts as $\alpha$.  We obtain different necessary conditions by requiring the coefficient of each power of $q$ to be symmetric.  Following \cites{Chow99,SW16,Ell17}, we use the theory of $P$-partitions to interpret these coefficients as sums over acyclic orientations of $\G$ (Theorem~\ref{thm:poset-expansion}).  A first application of this approach is a concise proof of the main necessary condition for symmetry due to Gillespie--Pappe--Salois~\cite{GPS24}*{Corollary~4.11}: every acyclic connected symmetric graph has a directed Hamiltonian path. In particular, every acyclic connected symmetric graph has exactly one source and exactly one sink. When we allow directed cycles, we get the following analogue.

\begin{thm}\label{thm:source-sink}
Every connected symmetric graph has at most one source and at most one sink.
\end{thm}

This statement cannot be refined in the sense that there exist connected symmetric graphs of all four allowed types: no sources or sinks, one of each, or one but not the other.

A leaf whose incident edge is directed away from (resp.\ toward) its neighbor is called an \emph{out-leaf} (resp.\ \emph{in-leaf}). Theorem~\ref{thm:source-sink} implies that a connected symmetric graph has at most one out-leaf and at most one in-leaf, and hence at most two leaves. Strengthening Theorem~\ref{thm:source-sink}, we prove that the condensation graph of a connected symmetric graph has exactly one source and exactly one sink (Theorem~\ref{thm:source-sink-scc}). These results on sources and sinks follow from the expansion in Theorem~\ref{thm:poset-expansion} and the theory of quasisymmetric power sums. 

We apply the condensation theorem to orientations of unicyclic graphs. When the unique cycle is directed, even the top coefficient of $\cqf$ can be symmetric only when $\G$ is the directed cycle itself (Theorem~\ref{thm:directed-unicyclic}). Together with the acyclic case from our companion paper~\cite{As+26a}, this gives the complete classification (Corollary~\ref{cor:unicyclic-classification}).

\textbf{Outline.} Section~\ref{sec:triples} proves Theorem~\ref{thm:intro:triples}. Section~\ref{sec:stars} develops the general star equalities and appealing special cases, including Theorem~\ref{thm:intro:claws}. Section~\ref{sec:posets} studies the coefficients of $q$ through acyclic orientations and $P$-partitions, proving Theorem~\ref{thm:source-sink} and the restrictions on leaves. Section~\ref{sec:condensation} studies condensation graphs and poses questions about semi-connectedness. In
Section~\ref{sec:directed-unicyclic}, we complete the classification of
symmetric orientations of unicyclic graphs. Finally, Section~\ref{sec:balance} establishes a family of necessary conditions involving vertex degrees, and explores their applicability. Though ostensibly different, the conditions in Section~\ref{sec:balance} are shown to be equivalent to the star equalities. 

\section{Outgoing and incoming triples}\label{sec:triples}

Our first necessary condition comes from comparing colorings whose contents differ by an adjacent transposition. Let $O(\G)$ (resp.\ $I(\G)$) denote the set of outgoing (resp.\ incoming) triples in $\G$.  As is standard, we use $i^m$ to denote a part $i$ appearing $m$ consecutive times in a composition.

\begin{proof}[Proof of Theorem~\ref{thm:intro:triples}]

The result is immediate when $n<3$, so assume that $n\geq 3$. Let $\kappa$ be a coloring of $\G$ with content $(2,1^{n-2})$. Let $u$, $u'$ and $v$ be the vertices satisfying $\kappa(u) = \kappa(u') = 1$ and $\kappa(v) = 2$. Since $u$ and $u'$ both have color $1$, we may label them so that $u$ is a neighbor of $v$ whenever $v$ has one neighbor in $\{u,u'\}$. We apply the involution $\Psi$ obtained by interchanging the colors $1$ and $2$ and fixing all other colors, which maps proper colorings with content $(2,1^{n-2})$ to proper colorings with content $(1,2,1^{n-3})$.  Only edges with endpoints colored 1 and 2 can change their ascent status under $\Psi$; all other edges contribute equally before and after applying $\Psi$. If $v$ has no neighbor in $\{u,u'\}$, then $\Psi$ does not change the number of ascents. Otherwise, applying $\Psi$ changes the number of ascents according to the following cases.

\begin{enumerate}
\item If $v\to u$ and $u'$ is not a neighbor of $v$, then we have colors $2\to 1$, and the number of ascents increases by $1$.
\item If $u\to v$ and $u'$ is not a neighbor of $v$, then we have colors $1\to 2$, and the number of ascents decreases by $1$.
\item If we have $u \to v \to u'$ or its reverse, the number of ascents is unchanged. 
\item If $u, v, u'$ form an incoming triple (so we have colors $1 \rightarrow 2 \leftarrow 1$), the number of ascents decreases by 2.
\item If $u, v, u'$ form an outgoing triple (so we have colors $1 \leftarrow 2 \rightarrow 1$), the number of ascents increases by 2.  
\end{enumerate}
Observe that each coloring in case (1) corresponds bijectively to a unique coloring in case (2) by swapping the colors of $u$ and $v$ while other colors remain unchanged. Thus, when we sum over all colorings with content $(2,1^{n-2})$, the changes in the ascent number from the first two cases will cancel out.

For each fixed outgoing or incoming triple, there are $(n-3)!$ ways to assign the colors $3,\ldots,n-1$ to the remaining vertices. Consequently, the total number of ascents over all colorings with content $(2,1^{n-2})$ exceeds the total number of ascents over their images under $\Psi$ by
\[
2\bigl(|I(\G)|-|O(\G)|\bigr)(n-3)!.
\]
Let $f(q)$ and $g(q)$ denote the coefficients of $M_{(2,1^{n-2})}$ and $M_{(1,2,1^{n-3})}$ in $\cqf$, respectively. Since these two compositions are rearrangements of the same partition and $\G$ is symmetric, we have $f(q)=g(q)$. Moreover, observe that $f'(1)$ and $g'(1)$, their derivatives evaluated at $q=1$, give precisely the two total ascent counts compared above. Therefore,
\[
0=f'(1)-g'(1)=2\bigl(|I(\G)|-|O(\G)|\bigr)(n-3)!.
\]
It follows that $|I(\G)|=|O(\G)|$.
\end{proof}

Although this is just the case $r=2$ of Theorem~\ref{thm:stars}, we include the proof above since it is more intuitive than the proof of the general result while still illustrating the main ideas.  See also Remark~\ref{rmk:triple-violation}.

\begin{ex}
\[
\begin{tikzpicture}[
  scale=0.8, 
  transform shape, 
  baseline=(current bounding box.center), 
  vertex_style/.style={circle, draw, fill=gray!10, minimum size=0.55cm, inner sep=0pt},
  arrow_style/.style={-{Stealth[length=3.0mm, width=2mm]}, thick}
]
  \node[vertex_style] (v1) at (0,0) {$v_1$};
  \node[vertex_style] (v2) at (0,2) {$v_2$};
  \node[vertex_style] (v3) at (1, 3.6) {$v_3$};
  \node[vertex_style] (v4) at (2,2) {$v_4$};
  \node[vertex_style] (v5) at (2,0) {$v_5$};
  \path[arrow_style] (v1) edge (v2);
  \path[arrow_style] (v3) edge (v2);
  \path[arrow_style] (v4) edge (v3);
  \path[arrow_style] (v5) edge (v4);
  \path[arrow_style] (v5) edge (v1);
  \path[arrow_style] (v2) edge (v4);
\end{tikzpicture}
\]
For this graph, $(v_1, v_5, v_4)$ 
form an outgoing triple, and both $(v_1, v_2, v_3)$ and $(v_2, v_4, v_5)$ form incoming triples. The proof above predicts that there are $2\cdot (2-1)\cdot (5-3)!=4$ more ascents among colorings with content $(2,1,1,1)$ versus those with content $(1,2,1,1)$.  SageMath gives part of the CQF as 
\[
(q^5 + 9q^4  + 9q^3 + 5q^2)M_{(2, 1, 1, 1)} +
(2q^5 + 7q^4 + 7q^3 + 7q^2 + q)M_{(1,2,1,1)},
\]
which gives 78 versus 74 ascents, respectively.
\end{ex}

\begin{rmk}\label{rmk:triple-violation}
A typical way we use the triples equality and other necessary conditions is to efficiently show that certain graphs are nonsymmetric. It is natural to wonder how effective each necessary condition is in identifying nonsymmetric graphs. To give one data point, of the 235 connected nonsymmetric graphs with $n=5$ and at least one directed cycle, 180 of them violate the triples equality.
\end{rmk}

\section{Counting stars}\label{sec:stars}

We next provide a broad extension of the triples equality, followed by some applications.

\subsection{General star equalities}\label{subsec:general_stars}

For nonnegative integers $i,j$, an \emph{$(i,j)$-star} is an orientation of the star graph $K_{1,i+j}$ in which the central vertex has outdegree $i$ and indegree $j$. Note that outgoing and incoming triples are induced $(2,0)$- and $(0,2)$-stars, respectively.

Given a graph $\G$, let $S(i,j)$ be the set of induced $(i,j)$-stars of $\G$. Let $s_{i, j} = |S(i, j)|$ denote the number of induced $(i,j)$-stars. For each subset $U\subset V(\G)$, let $\ind{k}(U)$ be the number of independent sets of cardinality $k$ that are disjoint from $U$ and are not adjacent to any vertex of $U$.

\begin{thm}\label{thm:stars}
Let $\G$ be a symmetric graph on $n$ vertices, and let $1\leq r\leq n-1$. Then
\begin{equation}\label{eq:r-equality}
\sum_{i+j\leq r}(i-j)\sum_{U\in S(i,j)}\ind{r-i-j}(U)=0.
\end{equation}
\end{thm}

For small values of $r$, the equality has familiar interpretations. When $r=1$, only the terms $(i,j)=(1,0)$ and $(0,1)$ can contribute, and \eqref{eq:r-equality} becomes
\[
\sum_{v\in V}\dout{v}=\sum_{U\in S(1,0)}\ind{0}(U)=\sum_{U\in S(0,1)}\ind{0}(U)=\sum_{v\in V}\din{v}.
\]
Thus, the case $r=1$ recovers the Handshake Lemma for oriented graphs. When $r=2$, we can check that \eqref{eq:r-equality} recovers the triples equality. In subsequent sections, we will refer to \eqref{eq:r-equality} as the ``star equalities.''

\begin{proof}[Proof of Theorem~\ref{thm:stars}]
Let $\kappa$ be a coloring of $\G$ with content $(r,1^{n-r})$, and let $\Psi(\kappa)$ be obtained by interchanging the colors $1$ and $2$ and fixing all other colors. This defines a bijection from the colorings with content $(r,1^{n-r})$ to those with content $(1,r,1^{n-r-1})$. 

Let $\G_{1,2}$ be the subgraph induced by the vertices colored $1$ and $2$ by $\kappa$. The component of $\G_{1,2}$ containing the unique vertex colored $2$ is an induced $(i,j)$-star $U$ centered at that vertex, while every other component is an isolated vertex. Swapping the two colors preserves the ascent status of every edge outside $U$. Within $U$, the $i$ descents become ascents and the $j$ ascents become descents. Therefore,
\[
\asc(\Psi(\kappa))-\asc(\kappa)=i-j.
\]
Each coloring $\kappa$ of $\G$ with content $(r,1^{n-r})$ determines a unique induced star $U$. Conversely, fix an induced $(i,j)$-star $U$, give its center color $2$, and give its remaining vertices color $1$. The other $r-i-j$ vertices colored $1$ can be chosen in
$\ind{r-i-j}(U)$ ways, and the remaining colors can then be assigned
bijectively in $(n-r-1)!$ ways. We deduce that, corresponding to each $U \in S(i,j)$, there are exactly $(n-r-1)!\cdot\ind{r-i-j}(U)$ colorings with content $(r,1^{n-r})$.

Summing $\asc(\Psi(\kappa))-\asc(\kappa)$ over all colorings $\kappa$ with content
$(r,1^{n-r})$ gives
\begin{equation}\label{eq:star-equality-total}
\sum_{i+j\leq r}\sum_{U\in S(i,j)}
(i-j)(n-r-1)!\cdot\ind{r-i-j}(U).
\end{equation}
The symmetry of $\G$ implies that the coefficients of $M_{(r, 1^{n-r})}$ and $M_{(1,r,1^{n-r-1})}$ are equal.  Evaluating the derivatives of these coefficients at $q=1$ shows that $\sum_\kappa \asc(\kappa)=\sum_\kappa \asc(\Psi(\kappa))$, where both sums range over all colorings $\kappa$ with content $(r,1^{n-r})$.
 In other words, the displayed quantity \eqref{eq:star-equality-total} is $0$. The desired conclusion follows after factoring out $(n-r-1)!$.
\end{proof}

\begin{rmk}\label{rem:r-equality-simplify}
In fact, equation~\eqref{eq:r-equality} can be further simplified as
\[
\sum_{2\leq i+j\leq r}(i-j)\sum_{U\in S(i,j)}\ind{r-i-j}(U)=0.
\]
First, the contribution from $i+j=0$ vanishes because $i-j=0$. Next, when $i+j=1$, every directed edge $u\to v$ can be viewed as a $(1,0)$-star centered at $u$ and as a $(0,1)$-star centered at $v$. These two stars have the same vertex set, so their values of $\ind{r-1}$ agree, while their coefficients are $1$ and $-1$. Thus, the total contribution from $i+j=1$ also vanishes.
\end{rmk}

\subsection{The claw equality}\label{subsec:claws}

Specializing Theorem~\ref{thm:stars} to $r=3$ gives the following claw equality. When $i+j=3$, we have four types of claws indexed by $(3, 0)$, $(2, 1)$, $(1, 2)$, $(0, 3)$. 

\begin{thm}\label{thm:claw-equality}
Every symmetric graph $\G$ satisfies
\begin{equation}\label{eq:3-equality}
3s_{3,0}+s_{2,1}
+2\sum_{\substack{v_1\gets v_2\to v_3 \\ \operatorname{in} O(\G)}}
\ind{}(v_1,v_2,v_3)
=
3s_{0,3}+s_{1,2}
+2\sum_{\substack{v_1\to v_2\gets v_3 \\ \operatorname{in} I(\G)}}
\ind{}(v_1,v_2,v_3),
\end{equation}
where $\ind{}(v_1,v_2,v_3)$ is the number of vertices that are not adjacent to any of $\{v_1,v_2,v_3\}$.
\end{thm}

\begin{proof}
We specialize Theorem~\ref{thm:stars} to the case $r=3$ and apply Remark~\ref{rem:r-equality-simplify}. The terms with $i+j=3$ give the four claw counts, while those with $i+j=2$ give the two sums over outgoing and incoming triples in \eqref{eq:3-equality}.
\end{proof}

As an application of Theorem~\ref{thm:claw-equality}, we show that the number of induced claws in every symmetric graph is even.

\begin{proof}[Proof of Theorem~\ref{thm:intro:claws}]
Let $t$ denote the total number of induced claws in $\G$. We have
\[
s_{3,0}+s_{2,1}+s_{0,3}+s_{1,2}=t.
\]
Equation~\eqref{eq:3-equality} gives
\[
3s_{3,0}+s_{2,1}-3s_{0,3}-s_{1,2}=2k
\]
for some $k\in\Z$. Adding these two equations gives
\[
4s_{3,0}+2s_{2,1}-2s_{0,3}=2k+t.
\]
Since the left-hand side is even, $2k+t$ is even. Therefore, $t$ is even.
\end{proof}

\begin{ex}\label{ex:motivation-for-single-leaf-passthrough-necessary}
The following graph $\G$ is symmetric.

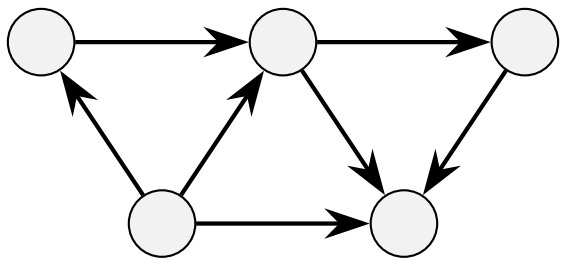
\begin{center}
\begin{tikzpicture}[
  scale=.8, 
  transform shape, 
  baseline=(current bounding box.center), 
  vertex_style/.style={circle, draw, fill=gray!10, minimum size=0.55cm, inner sep=0pt},
  arrow_style/.style={-{Stealth[length=3.0mm, width=2mm]}, thick}
]
  \node[vertex_style] (v1) at (1,0) {};
  \node[vertex_style] (v2) at (0,1.5) {};
  \node[vertex_style] (v3) at (2,1.5) {};
  \node[vertex_style] (v4) at (4,1.5) {};
  \node[vertex_style] (v5) at (3,0) {};
  \path[arrow_style] (v1) edge (v2);
  \path[arrow_style] (v2) edge (v3);
  \path[arrow_style] (v3) edge (v4);
  \path[arrow_style] (v1) edge (v3);
  \path[arrow_style] (v1) edge (v5);
  \path[arrow_style] (v4) edge (v5);
  \path[arrow_style] (v3) edge (v5);
\end{tikzpicture}
\end{center}
\noindent Let $\G'$ be obtained by attaching an out-leaf to the unique sink of $\G$. We ask whether $\G'$ is symmetric. Since $\G'$ has equally many outgoing and incoming triples, the triples equality alone does not rule out symmetry.  Instead, we can check that $s_{1,2}=1$ for $\G'$, whereas all other terms in~\eqref{eq:3-equality} are $0$, and hence $\G'$ is nonsymmetric. Alternatively, the nonsymmetry follows from the number of induced claws of $\G'$ being odd.   
\end{ex}

We next develop a criterion, based on Theorem~\ref{thm:claw-equality}, that is stronger than the triples equality for graphs obtained by attaching a single out-leaf to a symmetric graph. Even though it also exclusively counts triples, it shows that $\G'$ in the example above is nonsymmetric.

\begin{prop}\label{prop:single-leaf-passthrough-necessary}
Suppose $\G$ is symmetric and let $\G'$ be the graph obtained by attaching a single out-leaf at a vertex $v$ of $\G$. Let $\outgoing{v}$ and $\incoming{v}$ denote the numbers of outgoing and incoming triples in $
\G'$ that contain $v$, respectively. If $\G'$ is symmetric, then $v$ is a sink in $\G$ and $\incoming{v}=2\outgoing{v}$.
\end{prop}

\begin{proof} Since $\G$ is symmetric, we know $|O(\G)| = |I(\G)|$. Suppose $\G'$ is symmetric, and let $w$ be the new out-leaf. The new triples in $\G'$ are exactly those of the form $u\gets v\to w$, where $u$ is an out-neighbor of $v$ in $\G$. In particular, attaching $w$ does not change the number of incoming triples, so the number of outgoing triples must also be preserved, implying that $v$ is a sink in $\G$. As a result, $v$ is the center of every incoming triple counted by $\incoming{v}$, whereas it is \emph{not} the center of any outgoing triple counted by $\outgoing{v}$.

We compare the claw equality \eqref{eq:3-equality} for $\G$ and $\G'$. Write $s'_{i,j}$ for the number of induced $(i,j)$-stars in $\G'$, and write $\ind{}'(U)$ for the corresponding independence count in $\G'$.

First, we consider the star counts. As we reasoned above, $I(\G')=I(\G)$ and $O(\G')=O(\G)$. Attaching the out-leaf $w$ at the sink $v$ also creates no new $(3,0)$-, $(0,3)$-, or $(2,1)$-stars. The only star count appearing in \eqref{eq:3-equality} that possibly changes is $s_{1,2}$. Indeed, each incoming triple centered at $v$, together with the new edge $v\to w$, gives a new $(1,2)$-star, and every new $(1,2)$-star arises in this way. Therefore,
\[
s'_{3,0}=s_{3,0},\qquad
s'_{0,3}=s_{0,3},\qquad
s'_{2,1}=s_{2,1},\qquad
s'_{1,2}=s_{1,2}+\incoming{v}.
\]
Next, consider the terms involving $\ind{}$. Although the sets of outgoing and incoming triples do not change, their independence counts may change because of the new vertex $w$. For any triple $U\in O(\G)\cup I(\G)$, we have
\[
\ind{}'(U)=
\begin{cases}
\ind{}(U), & \text{if } v\in U,\\
\ind{}(U)+1, & \text{if } v\notin U.
\end{cases}
\]
Indeed, $w$ is adjacent only to $v$, so it contributes one additional vertex to $\ind{}'(U)$ precisely when $v\notin U$. Since there are $\outgoing{v}$ outgoing triples containing $v$ and $\incoming{v}$ incoming triples containing $v$, we have
\begin{align*}
\sum_{U\in O(\G')}\ind{}'(U)
&=
\left(\sum_{U\in O(\G)}\ind{}(U)\right)
+|O(\G)|-\outgoing{v},\\
\sum_{U\in I(\G')}\ind{}'(U)
&=
\left(\sum_{U\in I(\G)}\ind{}(U)\right)
+|I(\G)|-\incoming{v}. 
\end{align*}
Now apply \eqref{eq:3-equality} to $\G$ and $\G'$ separately and subtract the equality for $\G$ from the equality for $\G'$. Using the changes explained above, we are left with
\[
2\bigl(|O(\G)|-\outgoing{v}\bigr)
= \incoming{v} + 2\bigl(|I(\G)|-\incoming{v}\bigr).
\]
Since $|O(\G)|=|I(\G)|$, the preceding equality reduces to $\incoming{v}=2\outgoing{v}$, as desired.
\end{proof}

\begin{ex}\label{ex:refined-passthrough}
We return to the graphs $\G$ and $\G'$ in Example~\ref{ex:motivation-for-single-leaf-passthrough-necessary} to illustrate Proposition~\ref{prop:single-leaf-passthrough-necessary}. Here $v$ is the unique sink of $\G$. We know that $\G$ is symmetric; if we assume $\G'$ is also symmetric, we should have $\incoming{v}=2\outgoing{v}$. But for $\G'$, we have $\outgoing{v}=1$ and $\incoming{v}=1$, which contradicts $\incoming{v}=2\outgoing{v}$. Hence $\G'$ is \emph{nonsymmetric.}
\end{ex}

To close this section, note that the graph $\G'$ considered in Example~\ref{ex:refined-passthrough} is acyclic and has a directed Hamiltonian path from its unique source to its unique sink; this meets the main necessary condition established in~\cite{GPS24}, but Proposition~\ref{prop:single-leaf-passthrough-necessary} still shows that it is nonsymmetric. This demonstrates that our results give new obstructions even in the acyclic case, in addition to applying to graphs with directed cycles.

\section{The poset perspective}\label{sec:posets}

Rather than comparing coefficients in the $M$-basis, we now regard $\cqf$ as a polynomial in $q$ with coefficients in $\QSym$. Then $\cqf$ lies in $\Sym[q]$ if and only if every coefficient of a power of $q$ lies in $\Sym$. In this section, we develop necessary conditions for symmetry that can be obtained from this viewpoint.

\subsection{A concise proof of the GPS necessary conditions}\label{subsec:gps-proof}

We give a short alternative derivation of the necessary conditions from \cite{GPS24}. Two key ingredients are the same, namely the associated poset and Dilworth's Theorem, which enters our proof via \cite{Stan11}*{Exer.~3.166(a)}.

\begin{thm}[\cite{GPS24}]\label{thm:gps_hamiltonian}
If $\G$ is acyclic, connected, and symmetric, then $\G$ has a directed Hamiltonian path.  Consequently, it has a unique source and unique sink.
\end{thm}  

We will prove this using Stanley's theory of $P$-partitions. Given a poset $P$ with elements $\{1,\ldots,n\}$, a \emph{strict} (resp.\ \emph{weak}) $P$-\emph{partition} is a function $f\colon P \to \Zp$ that is strictly (resp.\ weakly) order-preserving.  Reminiscent of the definition of the chromatic symmetric function, the \emph{strict $P$-partition enumerator} is defined by
\[
\strictkp = \sum_f \prod_{p \in P} x_{f(p)},
\]
where the sum is over all strict $P$-partitions. The \emph{weak $P$-partition enumerator} is defined analogously and is denoted $\weakk$.  We see that both enumerators are in $\QSym$.

We say that a poset is \emph{connected} if its Hasse diagram is connected as an undirected graph. A key ingredient in our alternative proof is the following classification of posets with symmetric $\strictkp$, due to Stanley.

\begin{prop}\label{prop:chain_symmetric}
Let $P$ be a connected poset. The strict $P$-partition enumerator $\strictkp$ is symmetric if and only if $P$ is a chain.
\end{prop}

\begin{proof} By \cite{Stan11}*{Exer.~3.166(a)}, the weak $P$-partition enumerator $\weakk$ is symmetric if and only if $P$ is a disjoint union of chains.   
We then apply an involution, denoted $\fourierpsi$ in \cite{LMvW13}*{p.~47} and $\hat{\omega}$ in \cite{Stan23}*{Exer.~7.94(a)}, which preserves symmetry and maps $\weakk$ to $\strictkp$.  Since $P$ is connected, $\strictkp$ is symmetric if and only if $P$ is a chain.
\end{proof}

\begin{proof}[Proof of Theorem~\ref{thm:gps_hamiltonian}] 
Since $\G=(V,E)$ is acyclic, we can construct a poset $\pg$ on $V$ defined by $u \leq v$ if there is a directed path from $u$ to $v$. We will show that $\pg$ is a chain.

Consider the coefficient of $q^{|E|}$ in $\cqf$. The colorings that contribute to this coefficient have an ascent on every edge, so they are precisely the strictly order-preserving maps from $\pg$ to $\Zp$. Therefore, this coefficient is exactly the strict $P$-partition enumerator $\strictk$.  See \cite{ABM23} for a full example, and its references for more background on $P$-partitions. 

Since $\G$ is symmetric, $\strictk$ is symmetric. The connectedness of
$\G$ implies that $\pg$ is connected, since the endpoints of every edge of $\G$ are comparable in $\pg$. Therefore, $\pg$ is a chain by Proposition~\ref{prop:chain_symmetric}.

Since $\pg$ is a chain, write its elements as
\[
v_1<v_2<\cdots<v_n.
\]
By definition of $\pg$, for each $i<n$, there is a directed path in $\G$ from $v_i$ to $v_{i+1}$. Since no element of $\pg$ lies strictly between $v_i$ and
$v_{i+1}$, this path must consist of the single edge $v_i\to v_{i+1}$.
Thus, 
\[
v_1\to v_2\to\cdots\to v_n
\]
is a directed Hamiltonian path in $\G$. The acyclicity of $\G$ implies that $v_1$ is a source and $v_n$ is a sink, and this directed path shows they are the unique source and sink, respectively.
\end{proof}

With a little more work, we can give an ``if and only if'' analogue of Theorem~\ref{thm:gps_hamiltonian}.  It shows that, in the acyclic case, a much weaker condition than the symmetry of $\G$ is needed to deduce that $\G$ has a directed Hamiltonian path.  

\begin{cor}\label{cor:hamiltonian_tfae}
If $\G$ is acyclic and connected, then the following are equivalent.
\begin{enumerate}
\item $\G$ has a directed Hamiltonian path.
\item $\strictk = M_{1^n}$, i.e., the coefficient of $q^{|E|}$ in $\cqf$ is $M_{1^n}$. 
\item $\strictk$ is symmetric, i.e., the coefficient of $q^{|E|}$ in $\cqf$ is symmetric.
\end{enumerate}
\end{cor}

\begin{proof} 
We will prove (1) $\Rightarrow$ (2) $\Rightarrow$ (3) $\Rightarrow$ (1).

If $\G$ has a directed Hamiltonian path, then $P(\G)$ is a chain, by definition of $P(\G)$.  Direct computation then gives $\strictk = M_{1^n}$, and the proof above of Theorem~\ref{thm:gps_hamiltonian} explains why $\strictk$ equals the coefficient of $q^{|E|}$ in $\cqf$.
The implication (2) $\Rightarrow$ (3) is immediate, and (3) $\Rightarrow$ (1) holds because the only symmetry used in the proof of Theorem~\ref{thm:gps_hamiltonian} is the symmetry of the coefficient of $q^{|E|}$.
\end{proof}

As an immediate consequence of Theorem~\ref{thm:gps_hamiltonian} and Corollary~\ref{cor:hamiltonian_tfae}, if $\G$ is acyclic, connected, and symmetric, then the highest $q$-degree term in $\cqf$ is $M_{1^n}\,q^{|E|}$.

\subsection{Other powers and allowing cycles}

In the derivation above, we see that the GPS necessary conditions follow from just considering the coefficient of $q^{|E|}$, so it is natural to wonder if additional information can be gleaned from coefficients of other powers of $q$.  This question is particularly relevant when $\G$ has a directed cycle since then the highest power is always strictly less than $|E|$.  The theorem below follows from the first half of the proof of \cite{SW16}*{Theorem~3.1}, which in turn credits \cite{Chow99} for the approach, and the same method is also used in \cite{Ell17}*{Theorem~3.1}.  Our notation most closely follows Ellzey.

For a general $\G$, we use acyclic orientations of the underlying graph $G$ so that we can construct posets. Let $AO(G)$ denote the set of acyclic orientations of $G$. We denote the poset corresponding to $\Ga\in AO(G)$ by $P(\Ga)$ as above. Let $\asc(\Ga)$ denote the number of edges of $\Ga$ whose orientation matches that in $\G$, and let $AO_r(\G)$ denote the set of acyclic orientations $\Ga$ such that $\asc(\Ga)=r$.

\begin{thm}[\cites{Chow99,SW16,Ell17}]\label{thm:poset-expansion}  For any oriented graph $\G = (V, E)$,
\begin{equation}\label{eq:poset-expansion}
\cqf = \sum_{\Ga \in AO(G)} q^{\asc(\Ga)} \strictppe{P(\Ga)} \ = \ \sum_{r=0}^{|E|} q^r \sum_{\Ga \in AO_r(\G)} \strictppe{P(\Ga)}.
\end{equation}
\end{thm}

The rightmost expression gives an explicit formula for each coefficient of $q$ in $\cqf$. Notice that the term $r=|E|$ recovers the approach used in the proof of Theorem~\ref{thm:gps_hamiltonian}: the set $AO_{|E|}(\G)$ is nonempty if and only if $\G$ is acyclic, in which case the set's only element is $\G$ itself. Before proving the theorem, we illustrate the expansion in a small example.

\begin{ex}  Let $\G$ be the directed 4-cycle. We consider the values of $r$ in decreasing order.  See Figure~\ref{fig:poset-expansion} for a diagrammatic description.
\begin{itemize}
\item We know that $AO_4(\G)$ is empty since an element of $AO_4(\G)$ would have the same orientation as $\G$, and so could not be acyclic. Similarly, an element of $AO_0(\G)$ would have the opposite orientation, so again could not be acyclic.
\item By reversing any one of the four edges, we get four elements $\Ga$ in $AO_3(\G)$, and we see that $P(\Ga)$ is the 4-element chain in each case.
\item When $r=2$, there are two types of acyclic orientations. There are four pairs of adjacent edges, and when we reverse the orientations of any such pair, $P(\Ga)$ is isomorphic to the Boolean lattice $B_2$. In the other case, there are two pairs of opposite edges, and the Hasse diagram of $P(\Ga)$ is the complete bipartite graph $K_{2,2}$; see Figure~\ref{fig:poset-expansion}. 
\item The case $r=1$ is similar to the case $r=3$ and has the same outcome.
\end{itemize}
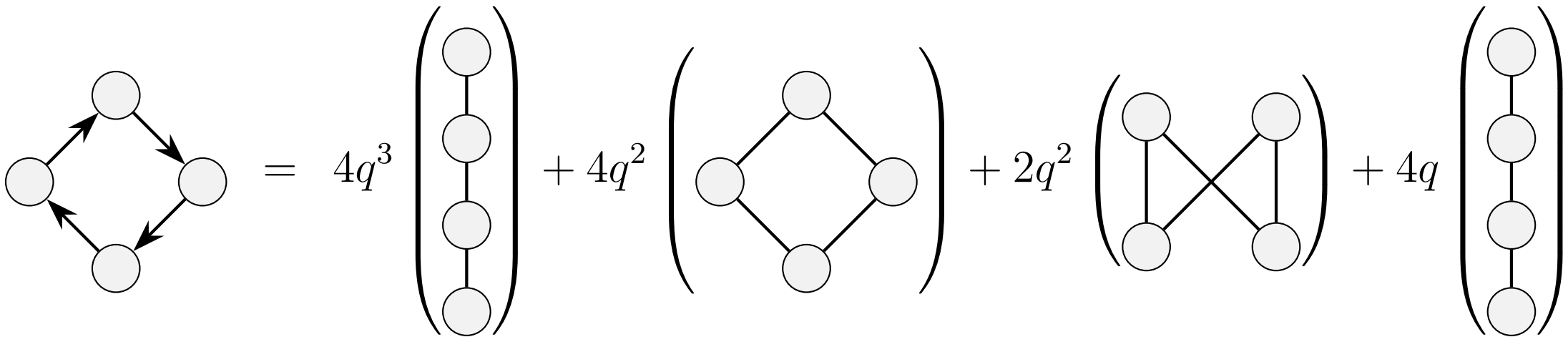
\begin{figure}[htbp]
\[
 \begin{tikzpicture}[
  scale=0.8, 
  transform shape, 
  baseline=(current bounding box.center), 
  vertex_style/.style={circle, draw, fill=gray!10, minimum size=0.55cm, inner sep=0pt},
  arrow_style/.style={-{Stealth[length=3.0mm, width=2mm]}, thick}
]
  \node[vertex_style] (v1) at (0,0) {};
  \node[vertex_style] (v2) at (-1,1) {};
  \node[vertex_style] (v3) at (1, 1) {};
  \node[vertex_style] (v4) at (0,2) {};
  \path[arrow_style] (v1) edge (v2);
  \path[arrow_style] (v2) edge (v4);
  \path[arrow_style] (v4) edge (v3);
  \path[arrow_style] (v3) edge (v1);
\end{tikzpicture}
 \ \ = \  \ 4q^3 \left( 
 \begin{tikzpicture}[
  scale=0.8, 
  transform shape, 
  baseline=(current bounding box.center), 
  vertex_style/.style={circle, draw, fill=gray!10, minimum size=0.55cm, inner sep=0pt},
]
  \node[vertex_style] (v1) at (0,0) {};
  \node[vertex_style] (v2) at (0,1) {};
  \node[vertex_style] (v3) at (0, 2) {};
   \node[vertex_style] (v4) at (0, 3) {};
  \draw[thick] (v1) -- (v2) -- (v3) -- (v4);
\end{tikzpicture}
 \right)
 +4q^2
 \left(
  \begin{tikzpicture}[
  scale=0.8, 
  transform shape, 
  baseline=(current bounding box.center), 
  vertex_style/.style={circle, draw, fill=gray!10, minimum size=0.55cm, inner sep=0pt},
]
  \node[vertex_style] (v1) at (0,0) {};
  \node[vertex_style] (v2) at (-1,1) {};
  \node[vertex_style] (v3) at (1, 1) {};
   \node[vertex_style] (v4) at (0, 2) {};
  \draw[thick] (v1) -- (v2) -- (v4) -- (v3) -- (v1);
\end{tikzpicture}
\right)
+2q^2\left(
 \begin{tikzpicture}[
  scale=0.8, 
  transform shape, 
  baseline=(current bounding box.center), 
  vertex_style/.style={circle, draw, fill=gray!10, minimum size=0.55cm, inner sep=0pt},
]
  \node[vertex_style] (v1) at (-0.75,0.25) {};
  \node[vertex_style] (v2) at (0.75,0.25) {};
  \node[vertex_style] (v3) at (-0.75, 1.75) {};
   \node[vertex_style] (v4) at (0.75, 1.75) {};
  \draw[thick] (v1) -- (v3) -- (v2) -- (v4) -- (v1);
\end{tikzpicture}
\right)
+4q \left( 
 \begin{tikzpicture}[
  scale=0.8, 
  transform shape, 
  baseline=(current bounding box.center), 
  vertex_style/.style={circle, draw, fill=gray!10, minimum size=0.55cm, inner sep=0pt},
]
  \node[vertex_style] (v1) at (0,0) {};
  \node[vertex_style] (v2) at (0,1) {};
  \node[vertex_style] (v3) at (0, 2) {};
   \node[vertex_style] (v4) at (0, 3) {};
  \draw[thick] (v1) -- (v2) -- (v3) -- (v4);
\end{tikzpicture}
 \right)
\]
\caption{Expanding the CQF of a directed 4-cycle according to Theorem~\ref{thm:poset-expansion}.}
\label{fig:poset-expansion}
\end{figure}
Using the theory of $P$-partitions \cite{Stan23}, we obtain
\begin{eqnarray*}
\cqf & = & 4q^3 F_{(1,1,1,1)} + 4q^2( F_{(1,2,1)} +  F_{(1,1,1,1)}) \\
&& {}+ 2q^2( F_{(2,2)} + F_{(2,1,1)} +  F_{(1,1,2)} +  F_{(1,1,1,1)}) + 4q  F_{(1,1,1,1)} \\
& = & 4q^3 M_{(1,1,1,1)} \\
&& {}+ q^2(2M_{(2,2)} + 4M_{(2,1,1)}  + 4M_{(1,2,1)} + 4M_{(1,1,2)} + 16M_{(1,1,1,1)}) + 4q M_{(1,1,1,1)},
\end{eqnarray*}
confirming the symmetry of $\G$. Here, $\{F_\alpha\}_\alpha$ is the basis of fundamental quasisymmetric functions, which can be defined by $F_\alpha = \sum_\beta M_\beta$ with the sum over all refinements $\beta$ of $\alpha$, i.e., $\beta$ is obtained from $\alpha$ by subdividing certain parts $\alpha_i$ into a composition of $\alpha_i$\,.
\end{ex}

\begin{proof}[Proof of Theorem~\ref{thm:poset-expansion}]
Every coloring $\kappa$ of $\G$ corresponds to an element of $AO(G)$ whereby $u$ is oriented toward $v$ if $\kappa(u) < \kappa(v)$.  For $\Ga \in AO(G)$, let the set of colorings $\kappa$ corresponding to $\Ga$ be denoted $C(\Ga)$.  As a coloring of $\G$, we see that every $\kappa$ in $C(\Ga)$ will have $\asc(\Ga)$ ascents, matching the power of $q$ in the middle expression in~\eqref{eq:poset-expansion}.  Since $\kappa$ colors the vertices $V$, we can also consider $\kappa$ as a coloring of $\Ga$.  In that setting, every edge of $\Ga$ will be an ascent of $\kappa$, and so $\kappa$ will yield a strict $P$-partition of $P(\Ga)$.  Together, the elements of $C(\Ga)$ will contribute $q^{\asc(\Ga)}\strictppe{P(\Ga)}$, yielding the middle expression in~\eqref{eq:poset-expansion}, which we see is equivalent to the rightmost expression.
\end{proof}

Before giving some consequences of Theorem~\ref{thm:poset-expansion}, it will help to connect acyclic orientations to another item from the literature.  Recall that a \emph{feedback arc set} is a set of directed edges whose removal makes $\G$ acyclic.  The \emph{feedback arc set number} of $\G$, denoted $\gamma(\G)$, is the minimum size of a feedback arc set of $\G$.

It is a folklore result that $\gamma(\G)$ is also the minimum number of edges whose \emph{reversal} makes $\G$ acyclic.  Since it is difficult to find a proof in the literature that does not involve further machinery, we provide a straightforward proof here. Certainly, if we have a set $A$ of edges whose reversal makes $\G$ acyclic, then removing the edges in $A$ instead also makes $\G$ acyclic.  In the other direction, suppose we have a feedback arc set $A$ of minimum size in $\G$. Since $A$ is inclusion-minimal, the lemma below implies that reversing the elements of $A$ yields an acyclic graph.

\begin{lem}\label{lem:reverse_acyclic}
Let $\G=(V,E)$ be a graph and $A \subseteq E$ be an inclusion-minimal feedback arc set. Let $\G'$ be the graph obtained from $\G$ by reversing the direction of all edges in $A$. Then $\G'$ is acyclic.
\end{lem}

\begin{proof}
We first show that, for every edge $(u,v)\in A$, there is a directed path from $v$ to $u$ in $(V,E\setminus A)$. Fix an edge $(u,v)\in A$. By inclusion-minimality, the set $A\setminus\{(u,v)\}$ is not a feedback arc set. Thus, the oriented graph
\[
(V,(E\setminus A)\cup\{(u,v)\})
\]
contains a directed cycle. Since $(V,E\setminus A)$ is acyclic, this cycle must use the edge $(u,v)$. Removing that edge from the cycle leaves a directed path from $v$ to $u$ in $(V,E\setminus A)$.

Suppose, to the contrary, that $\G'$ contains a directed cycle $C$. Whenever $C$ uses a reversed edge $v\to u$, corresponding to an edge $(u,v)\in A$, follow instead the directed path from $v$ to $u$ in $(V,E\setminus A)$. Together with the other edges of $C$, these paths form a closed directed walk in $(V,E\setminus A)$, which therefore contains a directed cycle. This contradicts the fact that $A$ is a feedback arc set.
\end{proof}

\begin{ex} Theorem~\ref{thm:poset-expansion} can be used to conclude nonsymmetry when a graph has directed cycles but a unique feedback arc set of minimum size.   For example, both cycles in the graph $\G$ on the left below can be broken by reversing the edge $v_2 \to v_4$, and this is the unique edge with that property. Thus $AO_{|E|-1}(\G)$ has a unique element $\Ga$, shown in the middle figure.  Then the coefficient of $q^{|E|-1}$ in $\cqf$ is $\strictppe{P(\Ga)}$, and the figure on the right shows $P(\Ga)$.  Since $P(\Ga)$ is not a chain, Proposition~\ref{prop:chain_symmetric} shows that $\strictppe{P(\Ga)}$ is nonsymmetric, implying that $\G$ is nonsymmetric.
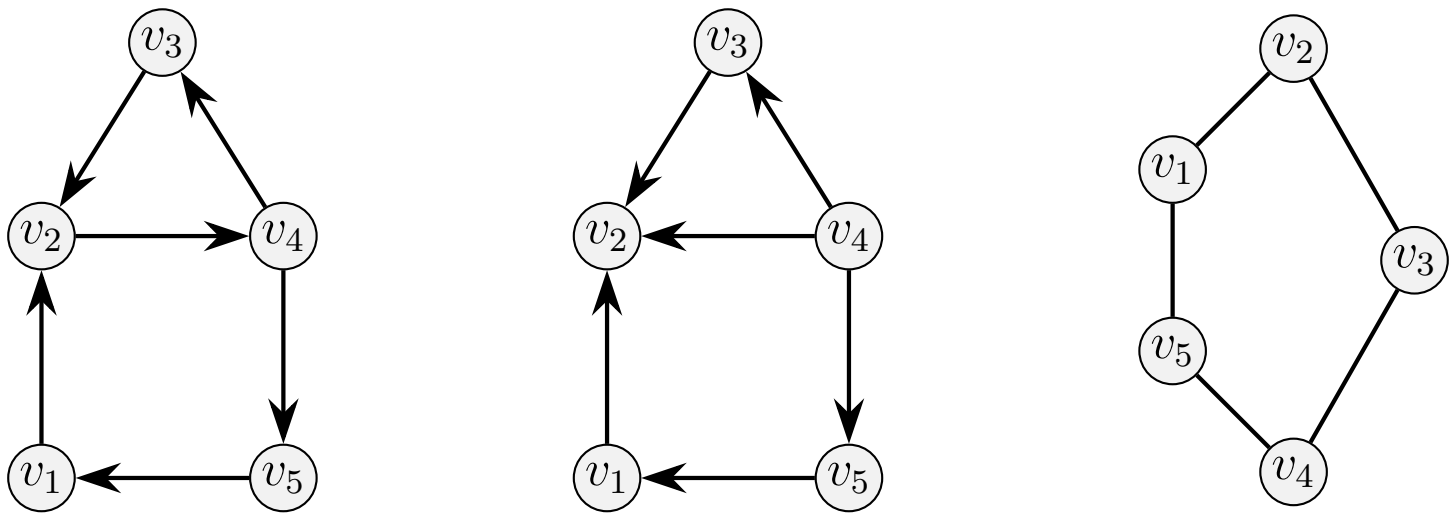
\[
\begin{tikzpicture}[
  scale=0.8, 
  transform shape, 
  baseline=(current bounding box.center), 
  vertex_style/.style={circle, draw, fill=gray!10, minimum size=0.55cm, inner sep=0pt},
  arrow_style/.style={-{Stealth[length=3.0mm, width=2mm]}, thick}
]
  \node[vertex_style] (v1) at (0,0) {$v_1$};
  \node[vertex_style] (v2) at (0,2) {$v_2$};
  \node[vertex_style] (v3) at (1, 3.6) {$v_3$};
  \node[vertex_style] (v4) at (2,2) {$v_4$};
  \node[vertex_style] (v5) at (2,0) {$v_5$};
  \path[arrow_style] (v1) edge (v2);
  \path[arrow_style] (v3) edge (v2);
  \path[arrow_style] (v4) edge (v3);
  \path[arrow_style] (v4) edge (v5);
  \path[arrow_style] (v5) edge (v1);
  \path[arrow_style] (v2) edge (v4);
\end{tikzpicture}
\quad\quad\quad\quad
\begin{tikzpicture}[
  scale=0.8, 
  transform shape, 
  baseline=(current bounding box.center), 
  vertex_style/.style={circle, draw, fill=gray!10, minimum size=0.55cm, inner sep=0pt},
  arrow_style/.style={-{Stealth[length=3.0mm, width=2mm]}, thick}
]
  \node[vertex_style] (v1) at (0,0) {$v_1$};
  \node[vertex_style] (v2) at (0,2) {$v_2$};
  \node[vertex_style] (v3) at (1, 3.6) {$v_3$};
  \node[vertex_style] (v4) at (2,2) {$v_4$};
  \node[vertex_style] (v5) at (2,0) {$v_5$};
  \path[arrow_style] (v1) edge (v2);
  \path[arrow_style] (v3) edge (v2);
  \path[arrow_style] (v4) edge (v3);
  \path[arrow_style] (v4) edge (v5);
  \path[arrow_style] (v5) edge (v1);
  \path[arrow_style] (v4) edge (v2);
\end{tikzpicture}
\quad\quad\quad\quad
\begin{tikzpicture}[
  scale=0.8, 
  transform shape, 
  baseline=(current bounding box.center), 
  vertex_style/.style={circle, draw, fill=gray!10, minimum size=0.55cm, inner sep=0pt},
]
  \node[vertex_style] (v1) at (-1,2.5) {$v_1$};
  \node[vertex_style] (v2) at (0,3.5) {$v_2$};
  \node[vertex_style] (v3) at (1, 1.75) {$v_3$};
  \node[vertex_style] (v4) at (0,0) {$v_4$};
  \node[vertex_style] (v5) at (-1,1) {$v_5$};
  \draw[thick] (v4) -- (v5) -- (v1) -- (v2) -- (v3) -- (v4);
\end{tikzpicture}
\]
The same argument applies to any collection of at least two directed cycles of arbitrary lengths that share exactly one edge and are otherwise vertex-disjoint; the resulting graph is nonsymmetric.
\end{ex}

\begin{ex} 
Even if a graph has multiple feedback arc sets of minimum size, we can still conclude nonsymmetry if the associated posets are all isomorphic and none is a chain. For example, consider a directed 3-cycle, and attach an in-leaf to each vertex.  Any one of the edges of the 3-cycle forms a feedback arc set, and reversing it gives one of the three elements of $AO_5(\G)$. The corresponding posets $P(\Ga)$ are all isomorphic but not chains. Thus, the coefficient of $q^5$  in $\cqf$ is $3\strictppe{P(\Ga)}$ for any $\Ga\in AO_5(\G)$, and $\strictppe{P(\Ga)}$ is nonsymmetric by Proposition~\ref{prop:chain_symmetric}.
\end{ex}

\subsection{Maximum sources and sinks}

In this subsection, we show one way to exploit Theorem~\ref{thm:poset-expansion} to get a new necessary condition for symmetry.

Given $r \in \mathbb{N}$ and $\G$ such that $AO_r(\G)$ is nonempty, let $\maxsources_r(\G)$ denote the maximum number of sources among all elements of $AO_r(\G)$, and define $\maxsinks_r(\G)$ analogously for sinks.

\begin{prop}\label{prop:max_sources}
For any symmetric $\G$ and any $r$ such that $AO_r(\G)$ is nonempty, we have
\[
\maxsources_r(\G) = \maxsinks_r(\G).
\]
\end{prop}

\begin{proof}[Proof of Proposition~\ref{prop:max_sources}]
Suppose $\G$ is symmetric, and let $\G_a \in AO_r(\G)$. If $\Ga$ has exactly $s$ sources and $t$ sinks, then $P(\Ga)$ has exactly $s$ minimal elements and $t$ maximal elements. Equivalently, $s$ is the largest integer for which $M_{(s,1^{n-s})}$ has nonzero coefficient in $\strictppe{P(\Ga)}$, and $t$ is the largest integer for which $M_{(1^{n-t},t)}$ has nonzero coefficient in $\strictppe{P(\Ga)}$.

Since $\G$ is symmetric, we know by Theorem~\ref{thm:poset-expansion} that  $K = \displaystyle \sum_{\Ga \in AO_r(\G)} \strictppe{P(\Ga)}$ is symmetric.  From the previous paragraph, we know that $\maxsources_r(\G)$ (resp.\ $\maxsinks_r(\G)$) is the maximum value of $s$ (resp.\ $t$) such that $M_{(s, 1^{n-s})}$ (resp.\ $M_{(1^{n-t}, t)}$) has nonzero coefficient in $K$.  Since $K$ is symmetric, the result follows.
\end{proof}

\begin{rmk}
If $\G$ is symmetric, the number of elements of $AO_r(\G)$ attaining $\maxsources_r(\G)$ equals that for $\maxsinks_r(\G)$. This follows from \cite{Ell17}*{Theorem~6.5}, since reversing all edges of a symmetric graph preserves its CQF \cite{SW16}*{Corollary~2.7} and interchanges sources and sinks.
\end{rmk}

\begin{ex}
The graph in Figure~\ref{fig:max_sources_example} satisfies the star equalities, but Proposition~\ref{prop:max_sources} implies its nonsymmetry. Indeed, reversing one edge can create at most one new sink, and reversing $v_5\to v_4$ gives an acyclic orientation in $AO_6(\G)$ with two sinks. Thus $\maxsinks_6(\G)=2$. On the other hand, reversing one edge can create at most one source, and reversing $v_3\to v_2$ gives an acyclic orientation in $AO_6(\G)$ with one source so $\maxsources_6(\G)=1$. 

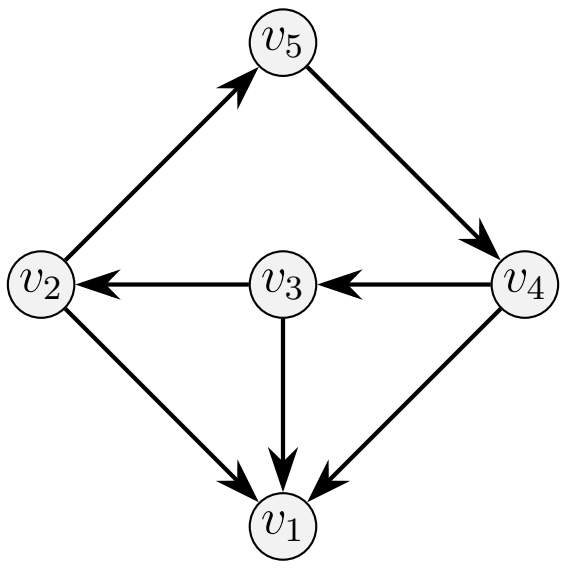
\begin{figure}[htbp]
\[
\begin{tikzpicture}[
  scale=0.8, 
  transform shape, 
  baseline=(current bounding box.center), 
  vertex_style/.style={circle, draw, fill=gray!10, minimum size=0.55cm, inner sep=0pt},
  arrow_style/.style={-{Stealth[length=3.0mm, width=2mm]}, thick}
]
  \node[vertex_style] (v1) at (0,0) {$v_1$};
  \node[vertex_style] (v2) at (-2,2) {$v_2$};
  \node[vertex_style] (v3) at (0, 2) {$v_3$};
  \node[vertex_style] (v4) at (2,2) {$v_4$};
  \node[vertex_style] (v5) at (0,4) {$v_5$};
  \path[arrow_style] (v2) edge (v1);
  \path[arrow_style] (v3) edge (v1);
  \path[arrow_style] (v4) edge (v1);
  \path[arrow_style] (v3) edge (v2);
  \path[arrow_style] (v4) edge (v3);
  \path[arrow_style] (v2) edge (v5);
  \path[arrow_style] (v5) edge (v4);
\end{tikzpicture}
\]
\caption{A graph whose nonsymmetry follows from Proposition~\ref{prop:max_sources}.}\label{fig:max_sources_example}
\end{figure}
\end{ex}

\subsection{Sources, sinks, and leaves}\label{subsec:source-sink}

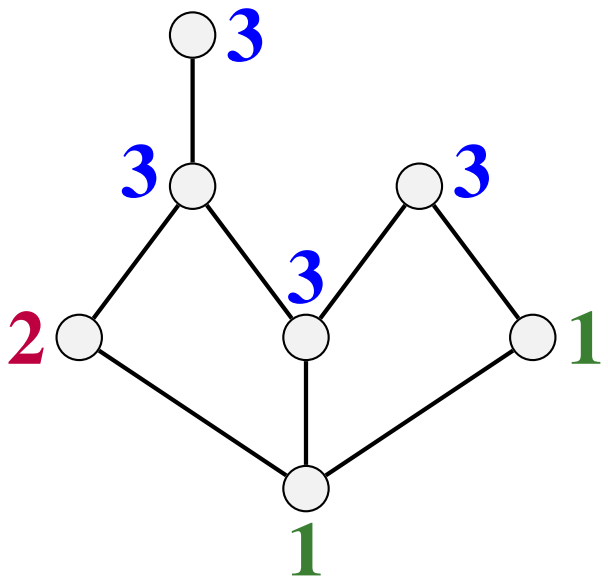
\begin{figure}[htbp]
    \centering
\begin{tikzpicture}[
  scale=1.0, 
  transform shape, 
  baseline=(current bounding box.center), 
  vertex_style/.style={circle, draw, fill=gray!10, minimum size=0.3cm, inner sep=0pt},
  arrow_style/.style={-{Stealth[length=3.0mm, width=2mm]}, thick}
]
  \node[vertex_style] (p1) at (0,0) {};
  \node[vertex_style] (p2) at (-1.5,1) {};
  \node[vertex_style] (p3) at (0,1) {};
  \node[vertex_style] (p4) at (1.5,1) {};
  \node[vertex_style] (p5) at (-0.75, 2) {};
  \node[vertex_style] (p6) at (0.75, 2) {};
  \node[vertex_style] (p7) at (-0.75, 3) {};
  \draw[thick] (p1) -- (p2) -- (p5) -- (p7);
  \draw[thick] (p1) -- (p3) -- (p5);
  \draw[thick] (p1) -- (p4) -- (p6) -- (p3);
  \draw (0,-0.4) node {\textcolor{OliveGreen}{\large\textbf{1}}};
   \draw (-1.85,1) node {\textcolor{purple}{\large\textbf{2}}};
   \draw (0,1.4) node {\textcolor{blue}{\large\textbf{3}}};
   \draw (1.85,1) node {\textcolor{OliveGreen}{\large\textbf{1}}};
  \draw (-1.1,2.1) node {\textcolor{blue}{\large\textbf{3}}};
  \draw (1.1,2.1) node {\textcolor{blue}{\large\textbf{3}}};
  \draw (-0.4,3) node {\textcolor{blue}{\large\textbf{3}}};
\end{tikzpicture}
    \caption{An example of a pointed $P$-partition with $\alpha=(2,1,4)$, where $f(p)$ is written next to each element $p$.}
\label{fig:pointed_p_partition}
\end{figure}

To prove Theorem~\ref{thm:source-sink}, we first need some background on  quasisymmetric power sums.  Recall that the symmetric power sums satisfy $\langle p_\lambda, p_\mu\rangle = z_\lambda \delta_{\lambda, \mu}$ where, for a composition $\alpha$, we have
\[
z_\alpha=\prod_{j\geq1}j^{m_j}m_j!,
\]
and $m_j$ is the number of parts of $\alpha$ equal to $j$. For $\alpha\vDash |P|$, meaning $\alpha$ is a composition of $|P|$, let $\mathcal O^*_\alpha(P)$ be the set of weakly order-preserving surjections $f\colon P\to\{1,\ldots,\ell(\alpha)\}$ such that $|f^{-1}(j)|=\alpha_j$ and each \emph{fiber} $f^{-1}(j)$ with the induced order has a unique minimal element. Notice that these $f$ are a subclass of weak $ P$-partitions; because of these unique minimal elements, they are called \emph{pointed $P$-partitions} in \cite{LiWe21}.  An example is given in Figure~\ref{fig:pointed_p_partition}.

We will work with the Type 1 quasisymmetric power sums $\Psi_\alpha$ from \cite{BDHMN20}. The set $\{\Psi_\alpha\}_\alpha$ forms a basis of $\QSym$,  in which $p_\lambda$ expands in the following satisfying way:
\begin{equation}\label{eq:power-refinement}
p_\lambda=\sum_{\alpha\sim\lambda}\Psi_\alpha\, , 
\end{equation}
where $\alpha\sim\lambda$ means that they have the same multiset of parts (see \cite{BDHMN20}*{Theorem~3.11}). This brings us to \cite{AS21}*{Theorem~5.4}, which gives the following expansion of the weak $P$-partition enumerator in the quasisymmetric power sum basis:
\begin{equation}\label{eq:AS}
\weakk=\sum_{\alpha\vDash |P|}\frac{|\mathcal O^*_\alpha(P)|}{z_\alpha}\Psi_\alpha\,.
\end{equation}
It follows from~\eqref{eq:power-refinement}  that a symmetric function has equal $\Psi$-coefficients on compositions with the same multiset of parts. Moreover, when $\weakk$ is symmetric, the coefficient of $p_\lambda$ in the $p$-expansion of $\weakk$ equals the coefficient of $\Psi_\lambda$ in the $\Psi$-expansion of $\weakk$.  We use $[\Psi_\alpha]H$ to denote the coefficient of $\Psi_\alpha$ in the $\Psi$-expansion of $H \in \QSym$, and similarly use $[p_\lambda]H$ when $H$ is symmetric.

Recall that an \emph{order ideal} of $P=(P,\leq_P)$ is a subset $I\subseteq P$ such that $x\in I$ and $y\leq_P x$ imply $y\in I$. An \emph{order filter} is defined dually. 

\begin{lem}\label{lem:positive-sum}
Let $P_1,\ldots,P_t$ be nonempty connected posets, each with $n$ elements. Let $c_1,\ldots,c_t>0$. If
\[
H=\sum_{i=1}^t c_iK_{P_i}
\]
is symmetric, then $H$ has nonnegative $p$-coefficients and $[p_n]H>0$. At least one $P_i$ has a unique minimal element, and at least one has a unique maximal element.
\end{lem}

\begin{proof}
Equation~\eqref{eq:AS} and our deduction following it imply nonnegative $p$-coefficients. Since $z_{(n)}=n$ and $\mathcal O^*_{(n)}(P)$ consists of the constant map precisely when $P$ has a unique minimal element,
\begin{equation}\label{eq:pn-coefficient}
[p_n]H=\frac1n
\sum_{\substack{1\leq i\leq t\\P_i\text{ has a unique minimal element}}}c_i\,.
\end{equation}
Hence, $[p_n]H>0$ will follow once we prove that at least one $P_i$ has a unique minimal element.  Suppose every $P_i$ has at least two minimal elements. Write $\min(P_i)$ for its set of minimal elements, and set
\[
m=\max_{\substack{1\leq i\leq t\\r\in\min(P_i)}}
|\uparrow_{P_i}r|,
\quad \text{where} \quad
\uparrow_{P_i}r=\{x\in P_i:r\leq_{P_i}x\}.
\]
Then $1\leq m<n$. Choose $P_i$ such that it contains an $r$ attaining the maximum. We obtain an element of $\mathcal O^*_{(1^{n-m},m)}(P_i)$ by using the filter $\uparrow_{P_i}r$ as the final fiber, and listing its complement in singleton fibers in a linear extension. Thus ~\eqref{eq:AS} gives
\begin{equation}\label{eq:positive-last}
[\Psi_{(1^{n-m},m)}]H>0.
\end{equation}

For a contradiction, we show $\mathcal O^*_{(m,1^{n-m})}(P_i)$ is empty for every $i$. Its first fiber would be an order ideal $I$ of size $m$ with a unique minimal element $r$. Then $r\in\min(P_i)$ and
\[
I\subseteq~\uparrow_{P_i}r,
\quad \text{yielding} \quad
m=|I|\leq|\uparrow_{P_i}r|\leq m,
\]
where the last inequality is by the maximality of $m$.
Thus $I=~\uparrow_{P_i}r$ is both a nonempty proper ideal and a filter, contradicting connectedness. Therefore,
\[
[\Psi_{(m,1^{n-m})}]H=0,
\]
contradicting symmetry and~\eqref{eq:positive-last}.

Reversing the poset orders reverses the compositions in the monomial expansions. The sum for the dual posets is therefore symmetric, so the same argument gives the assertion about maximal elements.
\end{proof}

Let $d$ be the largest integer such that $AO_d(\G)$ is nonempty. In other words, the feedback arc set number $\gamma(\G)$ equals $|E|-d$.  In Subsection~\ref{subsec:gps-proof}, we had the acyclic case where $d=|E|$, and we focused on the coefficient of $q^{|E|}$ in $\cqf$. Following the same thread for the general case, we let $F_{\G}$ be the coefficient of $q^d$ in $\cqf$, which we call the top coefficient. Recall the involution $\hat{\omega}$ from the proof of Proposition~\ref{prop:chain_symmetric}, which preserves symmetry and maps $\weakk$ to $\strictkp$.

\begin{lem}\label{lem:maximizing-orientation}
Let $\G$ be connected. If $F_{\G}$ is symmetric, then $AO_d(\G)$ contains an orientation with a unique source and an orientation with a unique sink. Moreover,
\begin{equation}\label{eq:H}
H_{\G}\colonequals \hat{\omega}(F_{\G})
=\sum_{\Ga\in AO_d(\G)}K_{P(\Ga)}(\mathbf{x})
\end{equation}
is symmetric, has nonnegative $p$-coefficients, and satisfies $[p_n]H_{\G}>0$.
\end{lem}

\begin{proof}
By Theorem~\ref{thm:poset-expansion},
\[
F_{\G}=\sum_{\Ga\in AO_d(\G)}\strictppe{P(\Ga)}.
\]
Applying the involution $\hat\omega$ from the proof of Proposition~\ref{prop:chain_symmetric} gives~\eqref{eq:H}. The connectedness of
$\G$ implies that $\Ga$ is connected. Then $P(\Ga)$ is connected since the endpoints of every edge of $\Ga$ are comparable in $P(\Ga)$. Lemma~\ref{lem:positive-sum} gives all the assertions, since the minimal and maximal elements of $P(\Ga)$ are the sources and sinks of $\Ga$\,, respectively.
\end{proof}

\begin{proof}[Proof of Theorem~\ref{thm:source-sink}]
Every source of $\G$ remains a source in every orientation in $AO_d(\G)$. To see this, let $v$ be a source of $\G$ and suppose $\G_b\in AO_d(\G)$ has an edge pointing into $v$. Reorient all edges incident to $v$ outward, leaving all other edges unchanged. The resulting orientation is acyclic: $v$ is now a source and the orientation on $V\setminus\{v\}$ is unchanged. Every changed edge now agrees with $\G$, so the number of agreements increases, contradicting the maximality of $d$.

By Lemma~\ref{lem:maximizing-orientation}, some orientation in $AO_d(\G)$ has a unique source, so $\G$ has at most one source. Similarly, $\G$ has at most one sink.
\end{proof}

Theorem~\ref{thm:source-sink} has the following immediate consequence.

\begin{cor}\label{cor:leaf-count}
Every connected symmetric graph has at most one in-leaf, at most one out-leaf, and at most two leaves in total.
\end{cor}

\section{Semi-connectedness and condensation}\label{sec:condensation}

\subsection{Semi-connectedness}

If $\G$ is a connected symmetric acyclic graph, then $\G$ admits a directed Hamiltonian path \cite{GPS24}*{Corollary~4.11}. This motivates asking which weaker directed-connectivity properties must hold for arbitrary symmetric oriented graphs.

Recall that a graph $\G$ is \emph{strongly connected} if for every pair of vertices $v$ and $w$ in $\G$, there exists a directed path from $v$ to $w$, \emph{and} a directed path from $w$ to $v$. We consider the following weaker connectivity condition, which is also known as \emph{unilaterally connected}.

\begin{defn}
An oriented graph is called \emph{semi-connected} if for every pair of vertices $v$ and $w$, there exists a directed path from $v$ to $w$, or from $w$ to $v$ (or both).
\end{defn}

This brings us to our main open question.

\begin{question}\label{quest:semi-connected}
If $\G$ is connected and symmetric, then is $\G$ semi-connected?
\end{question}

Using SageMath, we verified that Question~\ref{quest:semi-connected} has an affirmative answer for all connected symmetric oriented graphs on at most $8$ vertices.

Even though being semi-connected may seem at first to be a much weaker condition than having a directed Hamiltonian path, the two properties are equivalent for acyclic graphs.  To see this, note that if $\G$ is acyclic and semi-connected, then the corresponding poset $P(\G)$ exists, and any two of its elements are comparable.  Thus, $P(\G)$ is a total order, which implies that $\G$ has a directed Hamiltonian path.  In summary, semi-connectedness is an appropriate generalization of the Hamiltonian property to the case where we allow directed cycles.

As a way to approach Question~\ref{quest:semi-connected}, we next introduce the condensation graph of $\G$, which gives an equivalent formulation of semi-connectedness. Write $u\rightsquigarrow v$ if there is a directed path from $u$ to $v$ in $\G$.  A \emph{strongly connected component} (SCC) of $\G$ is an equivalence class under the relation defined by
\[
u\sim v
\quad\Longleftrightarrow\quad
u\rightsquigarrow v \text{ and } v\rightsquigarrow u.
\]

\begin{defn}\label{defn:condensation}
Let $\G$ be a graph. The \emph{condensation graph} $\Cond(\G)$ is the graph whose vertices are the SCCs of $\G$, with a directed edge $C\to D$ (for $C\neq D$) if there exist $u\in C$ and $v\in D$ with $u\to v$ an edge of $\G$.
\end{defn}
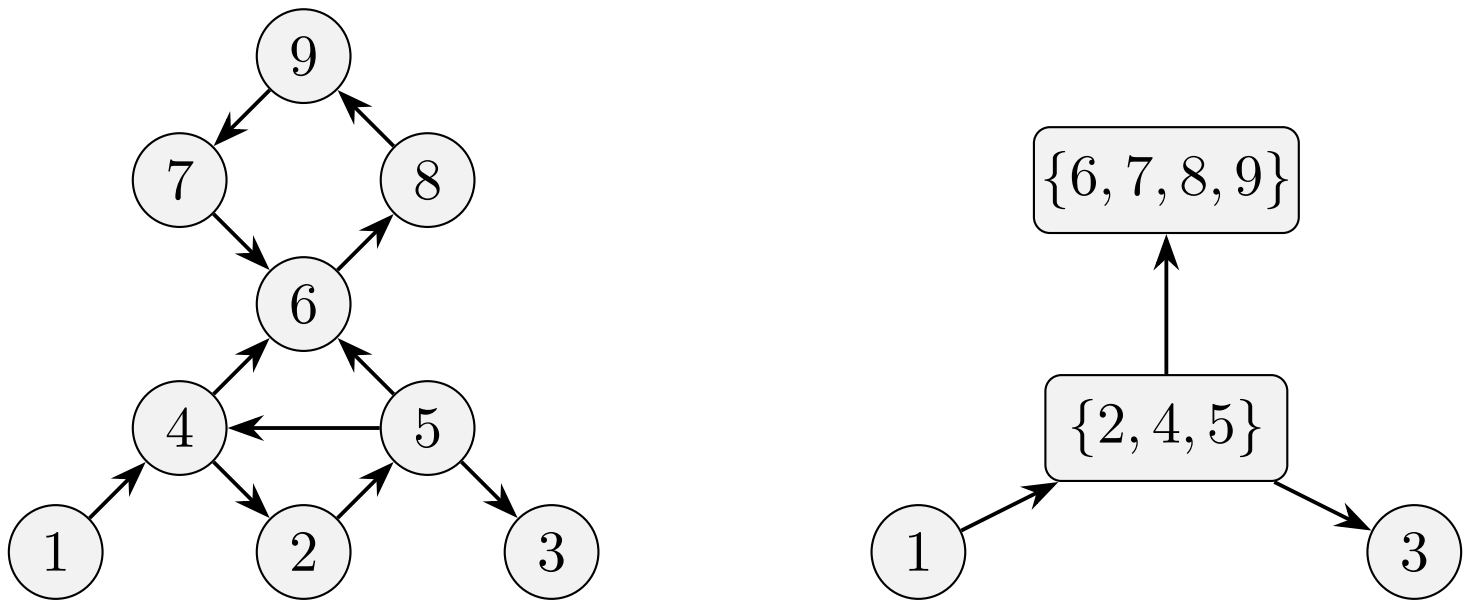
\begin{figure}[htbp]
\centering
\begin{tikzpicture}[
  scale=.82,
  vertex/.style={circle,draw,fill=gray!10,minimum size=6.2mm,inner sep=0pt,font=\small},
  arc/.style={-{Stealth[length=2.4mm,width=1.7mm]},line width=.72pt}
]
  \node[vertex] (g1) at (-2,0) {$1$};
  \node[vertex] (g2) at (0,0) {$2$};
  \node[vertex] (g3) at (2,0) {$3$};
  \node[vertex] (g4) at (-1,1) {$4$};
  \node[vertex] (g5) at (1,1) {$5$};
  \node[vertex] (g6) at (0,2) {$6$};
  \node[vertex] (g7) at (-1,3) {$7$};
  \node[vertex] (g8) at (1,3) {$8$};
  \node[vertex] (g9) at (0,4) {$9$};
  \draw[arc] (g1)--(g4);
  \draw[arc] (g4)--(g2);
  \draw[arc] (g2)--(g5);
  \draw[arc] (g5)--(g3);
  \draw[arc] (g4)--(g6);
  \draw[arc] (g5)--(g6);
  \draw[arc] (g5)--(g4);
  \draw[arc] (g6)--(g8);
  \draw[arc] (g8)--(g9);
  \draw[arc] (g9)--(g7);
  \draw[arc] (g7)--(g6);
\end{tikzpicture}
\qquad\qquad
\begin{tikzpicture}[
  scale=.82,
  vertex/.style={circle,draw,fill=gray!10,minimum size=6.2mm,inner sep=1.2pt,font=\small},
  component/.style={rectangle,rounded corners=3pt,draw,fill=gray!10,minimum width=16mm,minimum height=7mm,inner sep=1.2pt,font=\small},
  arc/.style={-{Stealth[length=2.4mm,width=1.7mm]},line width=.72pt}
]
  \node[vertex] (c1) at (-2,0) {$1$};
  \node[component] (c245) at (0,1) {$\{2,4,5\}$};
  \node[vertex] (c3) at (2,0) {$3$};
  \node[component] (c6789) at (0,3) {$\{6,7,8,9\}$};
  \draw[arc] (c1)--(c245);
  \draw[arc] (c245)--(c3);
  \draw[arc] (c245)--(c6789);
\end{tikzpicture}
\caption{A graph on the left and its condensation graph on the right. For singleton SCCs, we abbreviate $\{v\}$ as $v$.}
\label{fig:condensation-example}
\end{figure}

See Figure~\ref{fig:condensation-example} for an example. Note that $\Cond(\G)$ is acyclic, since the SCCs along a directed cycle in $\Cond(\G)$ would all be mutually reachable and hence equal.  This acyclicity is part of its draw for us: $\Cond(\G)$ is amenable to the results about acyclic graphs, such as those in Subsection~\ref{subsec:gps-proof}, while still capturing information about $\G$.  Another part of its appeal is the following connection.

\begin{lem}\label{lem:condensation-implies-semi-connected}
Let $\G$ be a graph and let $\Cond(\G)$ denote its condensation graph. Then $\G$ is semi-connected if and only if $\Cond(\G)$ has a directed Hamiltonian path.
\end{lem}

\begin{proof}
First suppose that $\Cond(\G)$ has a directed Hamiltonian path. Let $v,w\in V(\G)$ and let $C(v)$ and $C(w)$ be the strongly connected components containing $v$ and $w$, viewed as vertices of $\Cond(\G)$. If $C(v)=C(w)$, then $v$ and $w$ lie in the same strongly connected component, so there is a directed path from $v$ to $w$. Otherwise, $C(v)$ and $C(w)$ both lie on the directed Hamiltonian path in $\Cond(\G)$, so there is a directed path from $C(v)$ to $C(w)$ or from $C(w)$ to $C(v)$. Assume, without loss of generality, that there is a directed path from $C(v)$ to $C(w)$ in $\Cond(\G)$. By definition of the condensation graph, this lifts to a directed path in $\G$ from $v$ to $w$. Hence $\G$ is semi-connected.

Conversely, suppose that $\G$ is semi-connected. We show that $\Cond(\G)$ has a directed Hamiltonian path. Since $\Cond(\G)$ is acyclic, we can choose a topological ordering
\[
C_1,\ldots,C_k
\]
of its vertices; that is, an ordering in which every directed edge $C_a\to C_b$ satisfies $a<b$. Fix $i<k$, and choose vertices $v\in C_i$ and $w\in C_{i+1}$. Since $\G$ is semi-connected, there is a directed path from $v$ to $w$ or from $w$ to $v$ in $\G$. This gives a directed path from $C_i$ to $C_{i+1}$ or from $C_{i+1}$ to $C_i$ in $\Cond(\G)$. The latter is impossible because every directed path in a topological ordering moves from an earlier vertex to a later one. Thus, there is a directed path from $C_i$ to $C_{i+1}$. Since $C_i$ and $C_{i+1}$ are consecutive in the topological ordering, this path cannot contain an intermediate vertex, so $C_i\to C_{i+1}$ is an edge. Applying this to every $i<k$ gives
\[
C_1\to C_2\to\cdots\to C_k,
\]
a directed Hamiltonian path in $\Cond(\G)$.
\end{proof}

Observe that whenever $\G$ is acyclic, $\Cond(\G)=\G$. Thus, Lemma~\ref{lem:condensation-implies-semi-connected} gives an alternative and immediate reason why, in the acyclic case, semi-connectedness is equivalent to having a directed Hamiltonian path.

Also by Lemma~\ref{lem:condensation-implies-semi-connected}, Question~\ref{quest:semi-connected} is equivalent to asking whether $\Cond(\G)$ has a directed Hamiltonian path whenever $\G$ is symmetric. One tempting approach would be to prove the stronger assertion that $\Cond(\G)$ is symmetric whenever $\G$ is symmetric. Since $\Cond(\G)$ is acyclic, Theorem~\ref{thm:gps_hamiltonian} would then give the required directed Hamiltonian path. However, the stronger assertion is false, as the following example shows.

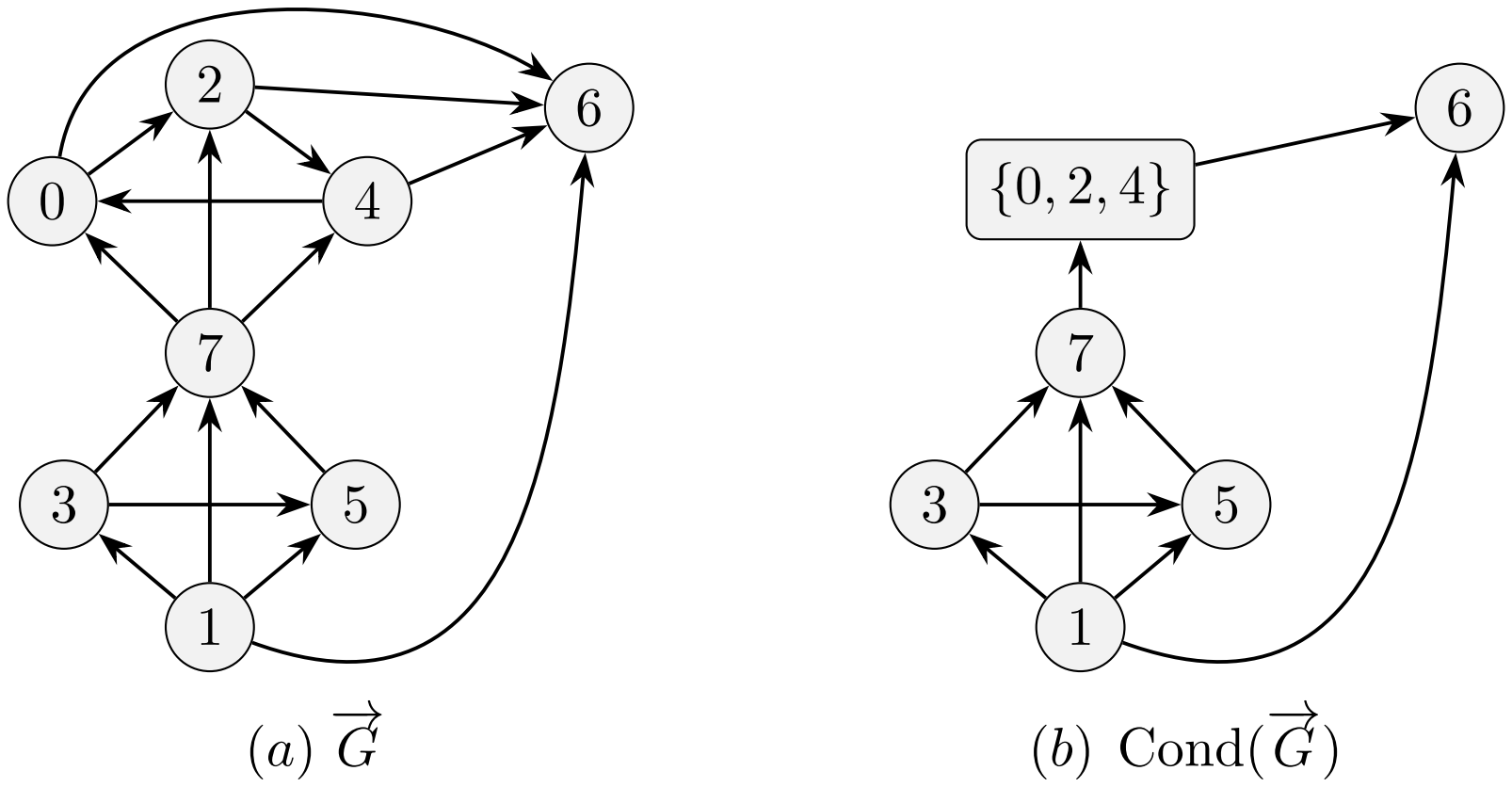
\begin{figure}[htbp]
\centering
\begin{tikzpicture}[
  scale=.82,
  vertex/.style={circle,draw,fill=gray!10,minimum size=6.2mm,inner sep=0pt,font=\small},
  arc/.style={-{Stealth[length=2.4mm,width=1.7mm]},line width=.72pt}
]
  \node[vertex] (g1) at (0,0) {$1$};
  \node[vertex] (g3) at (-1.25,1.05) {$3$};
  \node[vertex] (g5) at (1.25,1.05) {$5$};
  \node[vertex] (g7) at (0,2.35) {$7$};
  \node[vertex] (g0) at (-1.35,3.65) {$0$};
  \node[vertex] (g2) at (0,4.65) {$2$};
  \node[vertex] (g4) at (1.35,3.65) {$4$};
  \node[vertex] (g6) at (3.25,4.45) {$6$};
  \draw[arc] (g1)--(g3);
  \draw[arc] (g1)--(g5);
  \draw[arc] (g3)--(g5);
  \draw[arc] (g1)--(g7);
  \draw[arc] (g3)--(g7);
  \draw[arc] (g5)--(g7);
  \draw[arc] (g0)--(g2);
  \draw[arc] (g2)--(g4);
  \draw[arc] (g4)--(g0);
  \draw[arc] (g7)--(g0);
  \draw[arc] (g7)--(g2);
  \draw[arc] (g7)--(g4);
  \draw[arc] (g4)--(g6);
  \draw[arc] (g2)--(g6);
  \draw[arc] (g0)..controls (-1.0,5.75) and (1.9,5.45)..(g6);
  \draw[arc] (g1) to[out=-20,in=-95,looseness=1.25] (g6);
  \node[font=\small] at (.9,-1) {$(a)\ \G$};
\end{tikzpicture}
\qquad\qquad
\begin{tikzpicture}[
  scale=.82,
  vertex/.style={circle,draw,fill=gray!10,minimum size=6.2mm,inner sep=1.2pt,font=\small},
  component/.style={rectangle,rounded corners=3pt,draw,fill=gray!10,minimum width=16mm,minimum height=7mm,inner sep=1.2pt,font=\small},
  arc/.style={-{Stealth[length=2.4mm,width=1.7mm]},line width=.72pt}
]
  \node[vertex] (c1) at (0,0) {$1$};
  \node[vertex] (c3) at (-1.25,1.05) {$3$};
  \node[vertex] (c5) at (1.25,1.05) {$5$};
  \node[vertex] (c7) at (0,2.35) {$7$};
  \node[component] (c024) at (0,3.75) {$\{0,2,4\}$};
  \node[vertex] (c6) at (3.25,4.45) {$6$};
  \draw[arc] (c1)--(c3);
  \draw[arc] (c1)--(c5);
  \draw[arc] (c3)--(c5);
  \draw[arc] (c1)--(c7);
  \draw[arc] (c3)--(c7);
  \draw[arc] (c5)--(c7);
  \draw[arc] (c7)--(c024);
  \draw[arc] (c024)--(c6);
  \draw[arc] (c1) to[out=-20,in=-95,looseness=1.25] (c6);
  \node[font=\small] at (.9,-1) {$(b)\ \Cond(\G)$};
\end{tikzpicture}
\caption{A symmetric oriented graph whose condensation graph is nonsymmetric.}
\label{fig:condensation-counterexample}
\end{figure}

\begin{ex}\label{ex:condensation-counterexample}
Consider the graph $\G$ together with its condensation graph in Figure~\ref{fig:condensation-counterexample}. Note that the only non-singleton
strongly connected component of $\G$ is $\{0,2,4\}$. A direct CQF computation shows that $\G$ is symmetric. By contrast, $\Cond(\G)$ is nonsymmetric:
\begin{align*}
[M_{(2,2,1,1)}]\,\cqfh{\Cond(\G)}
&=q^8+2q^7+2q^6+3q^5+7q^4+8q^3+4q^2+q,\\
[M_{(2,1,2,1)}]\,\cqfh{\Cond(\G)}
&=q^8+3q^7+4q^6+3q^5+5q^4+7q^3+4q^2+q.
\end{align*}
Nevertheless, we observe that 
\[
1\to 3\to 5\to 7\to \{0,2,4\}\to 6
\]
is a directed Hamiltonian path in $\Cond(\G)$, so the example is still consistent with a positive answer to Question~\ref{quest:semi-connected}.  
\end{ex}

Let $\Cond(\G)=(V_C,E_C)$. Since $\Cond(\G)$ is acyclic, the top coefficient of $\cqfh{\Cond(\G)}$ is $\strictppe{P(\Cond(\G))}$. Lemma~\ref{lem:condensation-implies-semi-connected} and Corollary~\ref{cor:hamiltonian_tfae} give the following equivalent formulations of Question~\ref{quest:semi-connected}.
\begin{cor}\label{cor:tfae:semiconnected}
The following are equivalent questions.  If $\G$ is symmetric and connected, then
\renewcommand{\theenumi}{\alph{enumi}}
\begin{enumerate}
\item\label{item:semiconnected} is $\G$ semi-connected?
\item\label{item:cond_hamiltonian} does $\Cond(\G)$ have a directed Hamiltonian path?
\item is $P(\Cond(\G))$ a chain?
\item is the top coefficient of $\cqfh{\Cond(\G)}$ equal to $M_{1^{|V_C|}}$?
\item is the top coefficient of $\cqfh{\Cond(\G)}$ symmetric?
\end{enumerate}
\end{cor}

\subsection{Sources and sinks of the condensation graph}\label{subsec:source-sink-scc}

Although we are unable to answer any of the (equivalent) questions in Corollary~\ref{cor:tfae:semiconnected} in the affirmative, we build some evidence in their favor. Corollary~\ref{cor:root} and Theorem~\ref{thm:source-sink-scc} below prove necessary conditions closely related to Corollary~\ref{cor:tfae:semiconnected}\eqref{item:semiconnected} and~\eqref{item:cond_hamiltonian}, respectively. Theorem~\ref{thm:source-sink-scc} will also be essential in the next section.

Since $\Cond(\G)$ is finite and acyclic, it always has at least one source and at least one sink. We call an SCC of $\G$ a \emph{source SCC} (resp.\ \emph{sink SCC}) if it is a source (resp.\ sink) of $\Cond(\G)$. Since every source (resp.~sink) of $\G$ is also a singleton source SCC (resp.~sink SCC), the next result strengthens Theorem~\ref{thm:source-sink}.  It is strictly stronger since, by piecing together directed paths and directed cycles, one can construct a connected $\G$ that has no sources or sinks, but whose condensation graph has multiple sources and multiple sinks. Even though Theorem~\ref{thm:source-sink} cannot be used to establish nonsymmetry, such a graph is nonsymmetric by Theorem~\ref{thm:source-sink-scc}. 

Observe that Theorem~\ref{thm:source-sink-scc} relates to Corollary~\ref{cor:tfae:semiconnected} because having exactly one source and one sink is a necessary condition for an acyclic graph to have a directed Hamiltonian path.

\begin{thm}\label{thm:source-sink-scc}
If $\G$ is connected and symmetric, then $\Cond(\G)$ has exactly one source and exactly one sink.
\end{thm}

\begin{proof} As before, let $d$ be the largest integer such that $AO_d(\G)$ is nonempty. Let $C$ be a source SCC of $\G$, and let $\G_a\in AO_d(\G)$. We claim that every edge between $C$ and $V\setminus C$ points out of $C$ in $\G_a$. Let $Z$ be the set of all edges of $\G_a$ directed from
$V\setminus C$ into $C$. Assume, to the contrary, that $Z\neq\emptyset$. Since $C$ is a source SCC in $\G$, all the edges are directed from $C$ to $V\setminus C$ in $\G$. Thus, the orientation of each edge of $Z$ in $\G_a$ is opposite to that in $\G$. We reverse the direction of all edges of $\G_a$ in $Z$ (leaving all other edges unchanged) to obtain a new orientation $\G_b$ of $\G$.

Observe that $\G_b$ is acyclic, because a directed cycle in $\G_b$ cannot leave $C$ and return, so it would lie inside $C$ or inside $V\setminus C$, where the orientation is the same as $\G_a$ and hence acyclic. Consequently, $\G_b\in AO_{d+|Z|}(\G)$, contradicting the maximality of $d$. This completes the proof of our claim that every edge between $C$ and $V\setminus C$ points out of $C$ in $\G_a$.

The restriction of $\G_a$ to $C$ is acyclic, so it has at least one source vertex $x$. Therefore, for every neighbor $w$ of $x$ in $C$, we have a directed edge $x\to w$. By the previous claim, we also have $x\to w$ for every neighbor $w$ of $x$ in $V\setminus C$. We deduce that $x$ is a source of $\G_a$ globally. This shows that every orientation in $AO_d(\G)$ has a source vertex in each source SCC of $\G$. Applying this to the orientation with a unique source from Lemma~\ref{lem:maximizing-orientation} shows that $\G$ has at most one source SCC. It has at least one because $\Cond(\G)$ is acyclic. Hence, $\Cond(\G)$ has exactly one source.

Similarly, $\Cond(\G)$ has exactly one sink. 
\end{proof}

\begin{rmk}\label{rmk:source-sink-scc}
The proof of Theorem~\ref{thm:source-sink-scc} uses only the symmetry of the top coefficient $F_{\G}$, through Lemma~\ref{lem:maximizing-orientation}. Hence the theorem remains true under the weaker hypothesis that $\G$ is connected and $F_{\G}$ is symmetric.
\end{rmk}

We say a path from $u$ to $v$ \emph{changes direction at most once} if there exists a vertex $w$ on the path such that the path consists of a directed path from $u$ to $w$ and a directed path from $v$ to $w$.

\begin{cor}\label{cor:root}
Let $\G$ be connected and symmetric, with source SCC $S$ and sink SCC $T$. Then $s\rightsquigarrow v$ and $v\rightsquigarrow t$ for all $s\in S$, $t\in T$, and $v\in V$. 
Consequently, any two vertices of a connected symmetric graph are joined by a path that changes direction at most once.
\end{cor}

\begin{proof}
In the acyclic graph $\Cond(\G)$, every vertex is reachable from a source, which must be $S$ by Theorem~\ref{thm:source-sink-scc}. A directed path in $\Cond(\G)$ lifts to a directed path in $\G$ between any chosen vertices of its first and last SCCs. This gives $s\rightsquigarrow v$, and $v\rightsquigarrow t$ follows in the same way.

Let $u, v \in \G$.  Let $P_{ut}$ (resp.\ $P_{vt}$) be any directed path from $u$ (resp.\ $v$) to $t$.  These two paths must intersect at least once (possibly only at $t$), and let $p$ be the first vertex along $P_{ut}$ that also belongs to $P_{vt}$.  Then concatenating the path that follows $P_{ut}$ from $u$ to $p$, with the path that follows $P_{vt}$ from $v$ to $p$, gives a path that joins $u$ and $v$ and changes direction only at $p$.
\end{proof}

Note the contrast between Corollary~\ref{cor:root} and Question~\ref{quest:semi-connected} on semi-connectedness.

\begin{itemize}
    \item Corollary~\ref{cor:root}: Any two vertices of a connected symmetric graph are joined by a path that changes direction at most once.
    \item Question~\ref{quest:semi-connected}: Are any two vertices of a connected symmetric graph joined by a path that never changes direction?
\end{itemize}

\section{Unicyclic graphs with a directed cycle}\label{sec:directed-unicyclic}

Recall that an undirected graph is \emph{unicyclic} if it is connected and has exactly one cycle. If the underlying graph of $\G$ is unicyclic, then either $\G$ is acyclic or its unique cycle is directed. Our companion paper~\cite{As+26a} classifies the symmetric graphs in the acyclic case. When the unique cycle in $\G$ is directed, we now show that the symmetry of the top coefficient alone determines $\G$.

\begin{thm}\label{thm:directed-unicyclic}
Suppose that $\G$ is an orientation of a unicyclic graph, where the unique cycle $C$ is directed. The following statements are equivalent.
\begin{enumerate}
\item $\G$ is symmetric.
\item The top coefficient $F_{\G}$ of $\cqf$ is symmetric.
\item $\G$ is the directed cycle $C$.
\end{enumerate}
\end{thm}

\begin{proof}
The first condition immediately implies the second. A directed cycle has no outgoing or incoming triples, so the third implies the first by Proposition~\ref{prop:ellzey}. The only implication left to prove is that symmetry of $F_{\G}$ forces $\G=C$.

Let $n=|V(\G)|$ and let $m$ be the length of $C$; as usual, the \emph{length} of a path or cycle is its number of edges. Since the underlying graph is unicyclic, $\G$ has $n$ edges. Every coloring of $\G$ has at most $n-1$ ascents because colors cannot increase all the way around $C$. This bound is attained: reversing one edge of $C$ gives an acyclic orientation of $\G$, and coloring $\G$'s vertices $1,\ldots,n$ so that every edge points to a larger number in the acyclic orientation of $\G$ gives a coloring of our original $\G$ with $n-1$ ascents. We call a coloring with $n-1$ ascents \emph{maximizing}. Thus, $F_{\G}=[q^{n-1}]\,\cqf$ encodes the maximizing colorings.

Let $\kappa$ be maximizing, and let $x\to y$ be its unique descent, which lies on $C$. Then $\kappa$ strictly increases along every edge of the orientation $\G_{xy}$ obtained from $\G$ by reversing $x\to y$. In particular, $\kappa$ has the following property, which we use repeatedly:
\begin{center}
\textup{($\ast$)}\quad vertices of color $1$ are sources of $\G_{xy}$,
and vertices of the largest color are sinks of $\G_{xy}$\,.
\end{center}

\medskip\smallskip\noindent\textbf{The shape of $\G$.} Suppose that $F_{\G}$ is symmetric. Every edge outside $C$ is a bridge, so the strongly connected components of $\G$ are precisely the vertex set of $C$, and singletons. Hence $\Cond(\G)$ is the oriented tree obtained by contracting $C$ to a vertex. By the proof of Theorem~\ref{thm:source-sink-scc}, which uses only symmetry of $F_{\G}$ (see Remark~\ref{rmk:source-sink-scc}), this tree has a unique source and a unique sink. Since every leaf of the tree is a source or a sink, the tree has at most two leaves, which forces it to be a path. Its endpoints are then the source and the sink, and the path is directed (otherwise, some interior vertex would be an additional source or sink).

Consequently, $\G$ consists of $C$ together with an \emph{incoming path} of length $r\ge 0$ from a vertex $a$ to a vertex $u$ of $C$, and an \emph{outgoing path} of length $s\ge 0$ from a vertex $w$ of $C$ to a vertex $b$, where $u=w$ is allowed. The three figures below give examples. We have $n=m+r+s$, and our goal is to show that $r=s=0$.

\medskip\smallskip\noindent\textbf{Case 1: exactly one of $r$ and $s$ is positive.}

(Since $\G$ has exactly one claw for $m\geq 4$, we would like to simply apply Theorem~\ref{thm:intro:claws}, but because we are only assuming that $F_{\G}$ is symmetric, we must use a different approach.)

Suppose first that $r>0=s$. Reversing the cycle edge entering a vertex $v\ne u$ gives an acyclic orientation whose only sources are $a$ and $v$. Coloring both with $1$, and coloring the remaining vertices $2,\ldots,n-1$ so that every edge of this orientation points to a larger number gives a maximizing coloring of
content $(2,1^{n-2})$. On the other hand, since $s=0$, for every cycle edge $x\to y$ the only sink of $\G_{xy}$ is $x$. By~($\ast$), every maximizing coloring uses its largest color exactly once. Hence
\[
[M_{(2,1^{n-2})}]F_{\G}>0,\qquad [M_{(1^{n-2},2)}]F_{\G}=0,
\]
contradicting symmetry. If $s>0=r$, the same argument with sources and sinks interchanged shows that these two coefficients are $0$ and positive, respectively.

\medskip\smallskip\noindent\textbf{Case 2: $r,s>0$, and the path along $C$ from $w$ to $u$ has length at least $2$.}

Let $c$ be the successor of $w$ on $C$, so that $c\ne u$. Color the outgoing path from $w$ to $b$ with $1,2,\ldots,s+1$ in order, and give $a$ and $c$ the color $s+1$ as well. Then color the remaining $r-1$ off-cycle vertices of the incoming path with $s+2,\ldots,s+r$ in order, and finally the remaining $m-2$ cycle vertices with $s+r+1,\ldots,n-2$, in order starting from the successor of $c$. Since $a$, $b$, and $c$ are pairwise nonadjacent, this coloring is proper, and every edge except the cycle edge entering $w$ is an ascent. Hence it is a maximizing coloring with content $(1^s,3,1^{n-s-3})$; see Figure~\ref{fig:unicyclic-antichain} for the case $m=6$, $r=2$, and $s=3$.

\begin{figure}[htbp]
\centering
\begin{tikzpicture}[
  vertex/.style={circle,draw,fill=gray!10,minimum size=6.2mm,
                 inner sep=0pt,font=\small},
  arc/.style={-{Stealth[length=2.4mm,width=1.7mm]},line width=.72pt},
  every label/.style={font=\small,inner sep=2pt}
]
  \node[vertex,label=above:\large\textbf{1}] (w) at ( 1.8, 0) {$w$};
  \node[vertex,label={above:{\textcolor{blue}{\large\textbf{4}}}}] (c)
      at ( 0.9, 1.35) {$c$};
  \node[vertex,label=above:\large\textbf{6}] (v) at (-0.9, 1.35) {};
  \node[vertex,label=above:\large\textbf{7}] (u) at (-1.8, 0) {$u$};
  \node[vertex,label=below:\large\textbf{8}] (e) at (-0.9,-1.35) {};
  \node[vertex,label=below:\large\textbf{9}] (d) at ( 0.9,-1.35) {$d$};

  \node[vertex,label={above:{\textcolor{blue}{\large\textbf{4}}}}] (a)
      at (-4.4,0) {$a$};
  \node[vertex,label=above:\large\textbf{5}] (x) at (-3.1,0) {};

  \node[vertex,label=above:\large\textbf{2}] (y) at (3.1,0) {};
  \node[vertex,label=above:\large\textbf{3}] (z) at (4.4,0) {};
  \node[vertex,label={above:{\textcolor{blue}{\large\textbf{4}}}}] (b)
      at (5.7,0) {$b$};
  \path[arc] (w) edge (c) (c) edge (v) (v) edge (u)
             (u) edge (e) (e) edge (d);
  \draw[arc,dashed] (d) -- (w);
  \path[arc] (a) edge (x) (x) edge (u);
  \path[arc] (w) edge (y) (y) edge (z) (z) edge (b);
\end{tikzpicture}
\caption{The coloring from Case~2 with $m=6$, $r=2$, and $s=3$.
The vertices $a,b,c$ have the repeated color $4$, shown in blue,
and the dashed edge $d\to w$ is the only descent.}
\label{fig:unicyclic-antichain}
\end{figure}
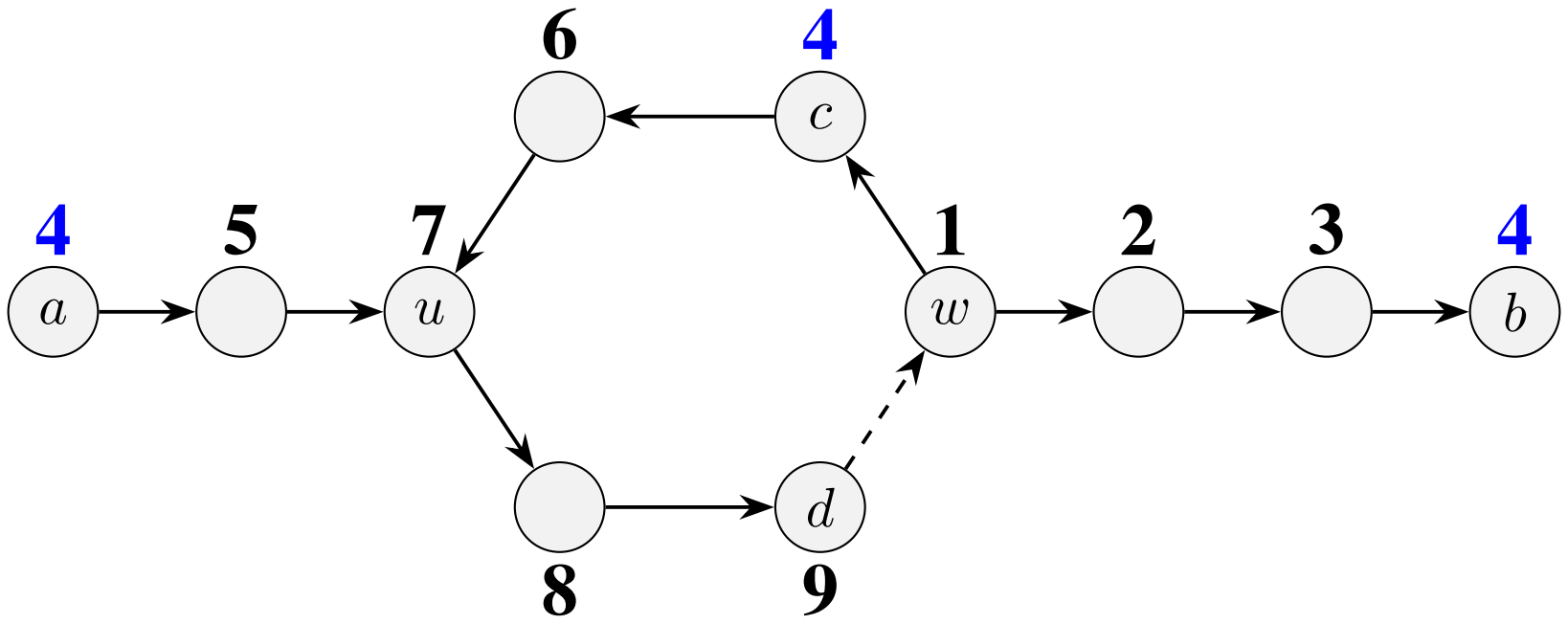

On the other hand, for every cycle edge $x\to y$, the only possible sources
of $\G_{xy}$ are $a$ and $y$. By~($\ast$), every maximizing coloring uses
color $1$ at most twice. Hence
\[
 [M_{(1^s,3,1^{n-s-3})}]F_{\G}>0,\qquad
 [M_{(3,1^{n-3})}]F_{\G}=0,
\]
contradicting symmetry.

\medskip\smallskip\noindent\textbf{Case 3: $r,s>0$, and $w=u$ or $w\to u$.}

Let $p$ be the predecessor of $u$ on $C$, so that $w$ is $u$ or $p$. Here both coefficients we compare are positive, so we compute their difference for the contents
\[
 \alpha=(1^{r-1},2,1^{m+s-1}),\qquad
 \beta=(1^r,2,1^{m+s-2}),
\]
which differ only in the repeated color: $r$ in $\alpha$ and $r+1$ in $\beta$. We show that
\begin{equation}\label{eq:directed-unicyclic-gap}
 [M_\alpha]F_{\G}-[M_\beta]F_{\G}=\binom{m+s-2}{s},
\end{equation}
which contradicts symmetry because the right-hand side is positive as $m>2$.

We use the involution $\psi_r$ from \cite{SW16}*{Proof of Theorem~4.5}, which exchanges colorings of contents
$\alpha$ and $\beta$, and is defined as follows.  First, $\psi_r$ preserves all colors not equal to $r$ or $r+1$.  Next, consider the subgraph $\G_{r,r+1}$ of $\G$ induced by vertices colored $r$ or $r+1$, which we see has at most two edges. If a connected component of $\G_{r,r+1}$ has a single edge, leave the colors unchanged. Otherwise, change the color $r$ to $r+1$ and vice versa throughout the component. Since $r$ and $r+1$ are consecutive, the ascent/descent status is preserved for all edges not contained in $\G_{r,r+1}$. Moreover, if $\G_{r,r+1}$ is a directed path of length $2$, it has one ascent both before and after applying $\psi_r$. Thus, $\psi_r$ changes the number of ascents only when $\G_{r,r+1}$ is an outgoing or incoming triple, whose two edges are then both descents or both ascents.  When both are ascents, applying $\psi_r$ causes the number of ascents to decrease by $2$.

In a maximizing coloring, such a triple must consist of two ascents, since there is only one descent in total. For content $\alpha$, this means an incoming triple whose center has color $r+1$; for content $\beta$, an outgoing triple whose center has color $r$. Call the maximizing colorings with such triples \emph{special}. Since $\psi_r$ perfectly matches the remaining maximizing colorings of the two contents, the left-hand side of~\eqref{eq:directed-unicyclic-gap} is the number of special $\alpha$-colorings minus the number of special $\beta$-colorings.

We first count the special $\alpha$-colorings; see
Figure~\ref{fig:unicyclic-interleaving} for an example. The only incoming triple of
$\G$ is centered at $u$, and its other two vertices are $p$ and the last
off-cycle vertex of the incoming path. In a special $\alpha$-coloring,
these three vertices carry the colors $r$ and $r+1$, with $u$ colored
$r+1$. Since the incoming path is increasing, its $r$ off-cycle vertices
have colors $1,\ldots,r$ in order. Every other vertex has a color larger
than $r+1$, which makes the cycle edge entering $p$ the descent. Hence the
colors increase along the $m-2$ cycle vertices strictly between $u$ and
$p$, and along the $s$ off-cycle vertices of the outgoing path, which
starts at $w\in\{u,p\}$. Conversely, because $u$ and $p$ have colors
smaller than $r+2$, every way of splitting the remaining $m+s-2$ colors
between these two increasing sequences gives a special $\alpha$-coloring.
There are $\binom{m+s-2}{s}$ such splittings. 

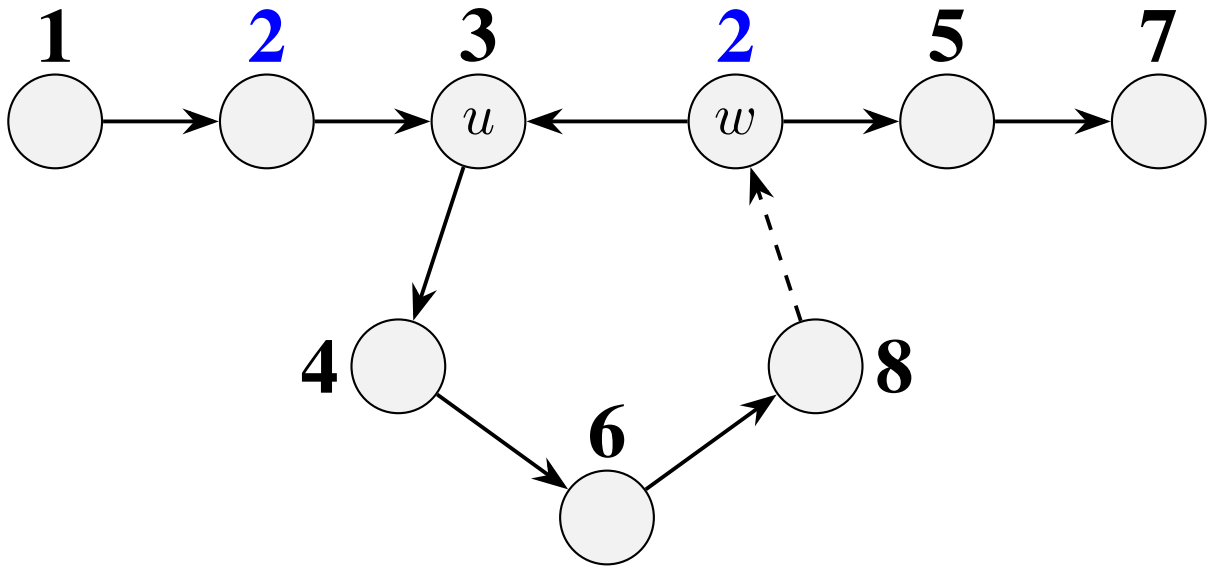
\begin{figure}[htbp]
\centering
\begin{tikzpicture}[
  vertex/.style={circle,draw,fill=gray!10,minimum size=6.2mm,
                 inner sep=0pt,font=\small},
  arc/.style={-{Stealth[length=2.4mm,width=1.7mm]},line width=.72pt},
  every label/.style={font=\small,inner sep=2pt}
]
  \node[vertex,label=above:\large\textbf{1}] (a) at (-3.65,1.2) {};
  \node[vertex,label={above:{\textcolor{blue}{\large\textbf{2}}}}] (x)
      at (-2.25,1.2) {};
  \node[vertex,label=above:\large\textbf{3}] (u) at (-0.85,1.2) {$u$};

  \node[vertex,label={above:{\textcolor{blue}{\large\textbf{2}}}}]
      (w) at (0.85,1.2) {$w$};
  \node[vertex,label=left:\large\textbf{4}] (v1) at (-1.38,-0.42) {};
  \node[vertex,label=above:\large\textbf{6}] (v2) at (0,-1.42) {};
  \node[vertex,label=right:\large\textbf{8}] (v3) at (1.38,-0.42) {};

  \node[vertex,label=above:\large\textbf{5}] (y) at (2.25,1.2) {};
  \node[vertex,label=above:\large\textbf{7}] (b) at (3.65,1.2) {};

  \path[arc] (a) edge (x) (x) edge (u);
  \path[arc] (w) edge (u) (u) edge (v1)
             (v1) edge (v2) (v2) edge (v3);
  \draw[arc,dashed] (v3) -- (w);
  \path[arc] (w) edge (y) (y) edge (b);
\end{tikzpicture}
\caption{A special $\alpha$-coloring from Case~3 with $m=5$,
$r=s=2$, and $w=p$. The outgoing path receives $5,7$ and the
remaining cycle vertices receive $4,6,8$. Each of the
$\binom{5}{2}=10$ such splits gives a special $\alpha$-coloring,
with the dashed edge as its only descent.}
\label{fig:unicyclic-interleaving}
\end{figure}

\begin{figure}[htbp]
\centering
\begin{tikzpicture}[
  vertex/.style={circle,draw,fill=gray!10,minimum size=6.2mm,
                 inner sep=0pt,font=\small},
  arc/.style={-{Stealth[length=2.4mm,width=1.7mm]},line width=.72pt},
  every label/.style={font=\small,inner sep=2pt}
]
  \begin{scope}
    \node[vertex,label={[xshift=6mm,yshift=-0.5mm]above:{\textbf{\textit{k}\,$\mathbf{\geq}$\,\textit{r}\,+\,2}}}] (z) at (-2.3,0) {};
    \node[vertex,label=above:\textbf{\textit{r}}] (w) at (0,0) {$w$};
    \node[vertex,label=above:{\textcolor{blue}{\textbf{\textit{r}\,+\,1}}}]
        (y) at (1.65,0) {};
    \node[vertex,
          label=left:{\textcolor{blue}{\textbf{\textit{r}\,+\,1}}}]
        (v) at (-1.25,-0.9) {};
    \node[vertex] (l) at (-1.2,-2.2) {};
    \node[vertex] (h) at ( 1.2,-2.2) {};
    \node[vertex] (t) at ( 1.25,-0.9) {};
    \path[arc] (w) edge (v) (w) edge (y)
               (v) edge (l) (h) edge (t) (t) edge (w);

    \draw[arc] (z.east) -- (-1.48,0);
    \draw[arc] (-3.12,0) -- (z.west);
    \node[font=\small] at (-1.15,0) {$\cdots$};
    \node[font=\small] at (-3.45,0) {$\cdots$};
    \draw[arc] (-0.78,0) -- (w.west);

    \draw[arc] (l.east) -- (-0.42,-2.2);
    \node[font=\small] at (0,-2.2) {$\cdots$};
    \draw[arc] (0.42,-2.2) -- (h.west);
    \node[font=\small] at (0,-1.3) {$C$};
  \end{scope}
  
  \begin{scope}[xshift=8.2cm]
    \node[vertex,label={[xshift=6mm,yshift=-0.5mm]above:{\textbf{\textit{k}\,$\mathbf{\geq}$\,\textit{r}\,+\,2}}}] (z)  at (-3.65,0) {};
    \node[vertex,label=above:{\textcolor{blue}{\textbf{\textit{r}\,+\,1}}}]
        (u) at (-1.5,0) {$u$};
    \node[vertex,label=above:\textbf{\textit{r}}] (w) at (0,0) {$w$};
    \node[vertex,label=above:{\textcolor{blue}{\textbf{\textit{r}\,+\,1}}}]
        (y) at (1.65,0) {};

    \node[vertex] (c) at (-2.05,-1.1) {};
    \node[vertex] (l) at (-1.95,-2.2) {};
    \node[vertex] (h) at ( 0.45,-2.2) {};
    \node[vertex] (t) at ( 0.55,-0.9) {};
    \path[arc] (w) edge (u) (w) edge (y)
               (u) edge (c) (c) edge (l)
               (h) edge (t) (t) edge (w);

    \draw[arc] (z.east) -- (-2.86,0);
    \draw[arc] (-4.44,0) -- (z.west);
    \node[font=\small] at (-2.57,0) {$\cdots$};
    \draw[arc] (-2.25,0) -- (u.west);
    \node[font=\small] at (-4.73,0) {$\cdots$};
    \draw[arc] (l.east) -- (-1.18,-2.2);
    \node[font=\small] at (-0.75,-2.2) {$\cdots$};
    \draw[arc] (-0.32,-2.2) -- (h.west);
    \node[font=\small] at (-0.75,-1.25) {$C$};
  \end{scope}
\end{tikzpicture}
\caption{There are no special $\beta$-colorings when $w=u$ (left) or $w=p$ (right). The two copies of $r+1$ in the outgoing triple at $w$ are shown in blue. The ellipses allow further vertices on the incoming path to $u$ and on the return path along $C$ from $u$ to $w$. Each of these paths contains a descent since it includes a color larger than its ending color.}
\label{fig:beta-forced-descents}
\end{figure}
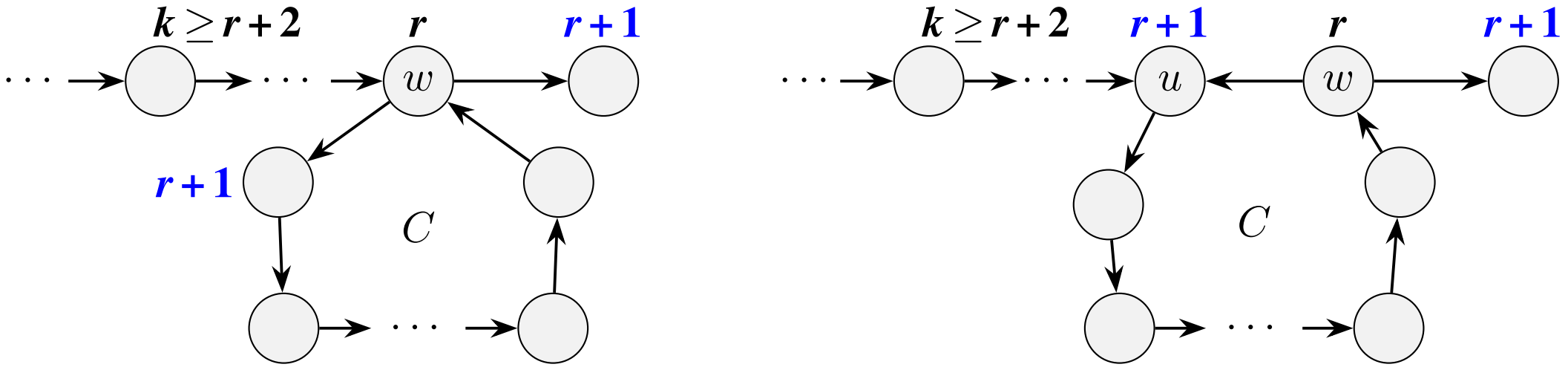

Finally, there are no special $\beta$-colorings, as illustrated
in Figure~\ref{fig:beta-forced-descents}. The only outgoing triple
of $\G$ is centered at $w$, so in a special $\beta$-coloring, $w$ has the
color $r$, which occurs only once, and both out-neighbors of $w$ have color
$r+1$. The $r$ off-cycle vertices of the incoming path have distinct colors, all different from $r$ and $r+1$. Since only $r-1$ colors
lie below $r$, one of these vertices has a color $k\ge r+2$. Following the
incoming path from this vertex to $u$, whose color is $r$ if $w=u$, or
$r+1$ if $w=p$, we encounter a descent. Together with the descent on $C$,
this gives two distinct descents, so the coloring cannot be
maximizing. This proves~\eqref{eq:directed-unicyclic-gap} and completes
the proof.
\end{proof}

\begin{cor}\label{cor:unicyclic-classification}
An orientation of a unicyclic graph is symmetric if and only if it has
one of the following forms.
\begin{enumerate}
\item A directed cycle.
\item A directed cycle with one edge reversed.
\item A transitively oriented triangle $u\to w\to v$, $u\to v$,
together with a possibly trivial directed path ending at $u$ and a
possibly trivial directed path starting at $v$.
\end{enumerate}
\end{cor}

\begin{proof}
If the unique cycle is directed, Theorem~\ref{thm:directed-unicyclic}
gives the first case. Otherwise, the orientation is acyclic, and the
classification in~\cite{As+26a}*{Theorem~1.7} gives precisely the
second and third cases.
\end{proof}

\section{Balancing degrees}\label{sec:balance}

We conclude by returning to the star equalities of Section~\ref{sec:stars}. We show that they are equivalent to conditions on degree sums over independent sets, as stated in Theorem~\ref{thm:I_r-balance} below. Furthermore, in the context of Theorem~\ref{thm:I_r-balance}, we demonstrate in Subsection~\ref{sub:hierarchy} that the combined conditions for $1,\dots,r$  become strictly stronger as $r$ increases.

\subsection{Summing degrees over independent sets}\label{subsec:indep_sets}

Throughout, $\dout{v}$ and $\din{v}$ denote, respectively, the outdegree and indegree of $v$ in $\G$. Let $\Ir(\G)$ denote the collection of independent sets of cardinality $r$ in the underlying undirected graph $G$.

\begin{thm}\label{thm:I_r-balance}
Let $\G$ be a symmetric graph on $n$ vertices, and let $1 \leq r \leq n-1$. Then
\begin{equation}\label{eq:I_r-balance}
\sum_{S\in \Ir(\G)} \sum_{v\in S} \dout{v} = \sum_{S\in \Ir(\G)} \sum_{v\in S} \din{v},
\end{equation}
or equivalently, 
\begin{equation}\label{eq:diff-balance}
\sum_{S\in \Ir(\G)} \sum_{v\in S} \diffdeg(v) \, = \, 0,
\end{equation}
where $\diffdeg(v)\colonequals \dout{v}-\din{v}$.
\end{thm}

\begin{rmk}
Note that when $r=1$, \eqref{eq:I_r-balance} is simply the Handshake Lemma for oriented graphs. For $r\geq 2$, Theorem~\ref{thm:I_r-balance} gives a nontrivial necessary condition for symmetry. Already for $r=2$, the equality is false for an outgoing or incoming triple. See the next subsection for an exploration of the strength of \eqref{eq:I_r-balance} as $r$ grows.
\end{rmk}

\begin{proof}[Proof of Theorem~\ref{thm:I_r-balance}]
Set
\[
\alpha=(r,1^{n-r})
\qquad\text{and}\qquad
\beta=(1^{n-r},r),
\]
and let $f(q)$ and $g(q)$ be the coefficients of $M_\alpha$ and $M_\beta$
in $\cqf$, respectively. Since $\G$ is symmetric, we have $f(q)=g(q)$. In particular, $f'(1)=g'(1)$.

Fix $S\in\Ir(\G)$ and a bijection
\[
\phi\colon V(\G)\setminus S \to \{2,\ldots,n-r+1\}.
\]
Pair the $\alpha$-coloring
\[
\kappa(v)=
\begin{cases}
1,&v\in S,\\
\phi(v),&v\notin S,
\end{cases}
\]
with the $\beta$-coloring
\[
\kappa'(v)=
\begin{cases}
n-r+1,&v\in S,\\
\phi(v)-1,&v\notin S.
\end{cases}
\]
Edges with both endpoints outside $S$ have the same ascent status in the two colorings. If an edge is directed from $S$ to its complement, then it is an
ascent under $\kappa$ and a descent under $\kappa'$. If an edge is directed from the complement of $S$ into $S$, then it is a descent under $\kappa$ and an ascent under $\kappa'$. Therefore,
\[
\asc(\kappa)-\asc(\kappa') \ = \ \sum_{v\in S}\dout{v} - \sum_{v\in S}\din{v} \ = \ \sum_{v \in S} \diffdeg(v)\,.
\]
There are $(n-r)!$ choices of $\phi$. Summing over all $S\in\Ir(\G)$ gives
\[
f'(1)-g'(1)=(n-r)!\sum_{S\in\Ir(\G)} \sum_{v \in S} \diffdeg(v)\,.
\]
Since $f'(1)=g'(1)$, we arrive at~\eqref{eq:diff-balance}.
\end{proof}

\begin{cor}\label{cor:sum-of-out-deg-squares}
Let $\G$ be a symmetric graph. Then
\[
\sum_{v\in V(\G)} \bigl(\dout{v}\bigr)^2 = \sum_{v\in V(\G)} \bigl(\din{v}\bigr)^2.
\]
\end{cor}

\begin{proof}
Write $\deg(v)\colonequals\dout{v}+\din{v}$ for the (undirected) degree of $v$ in the underlying graph.
Apply Theorem~\ref{thm:I_r-balance} with $r=2$ to obtain 
\begin{equation}\label{eq:d_plus_d_minus}
\sum_{\{u,v\}\in\I_2(\G)} \bigl(\dout{u}+\dout{v}\bigr)
=
\sum_{\{u,v\}\in\I_2(\G)} \bigl(\din{u}+\din{v}\bigr),
\end{equation}
where the sums range over unordered non-edges $\{u,v\}$ of the underlying graph.
Each $\dout{w}$ (resp.\ $\din{w}$) appears once for every non-neighbor of $w$, i.e., exactly $n-\deg(w)-1$ times. Hence \eqref{eq:d_plus_d_minus} is equivalent to
\[
\sum_{v\in V(\G)} \dout{v}\,\bigl(n-\deg(v)-1\bigr)
=
\sum_{v\in V(\G)} \din{v}\,\bigl(n-\deg(v)-1\bigr).
\]
Subtracting $(n-1)\sum_v \dout{v}=(n-1)\sum_v \din{v}$ (the Handshake Lemma for oriented graphs) from both sides yields
\[
\sum_{v\in V(\G)} \bigl(\dout{v}-\din{v}\bigr)\,\deg(v) = 0.
\]
Since $\deg(v)=\dout{v}+\din{v}$, we obtain
\[
\sum_{v\in V(\G)} \bigl(\dout{v}-\din{v}\bigr)\bigl(\dout{v}+\din{v}\bigr)=
\sum_{v\in V(\G)} \Bigl(\bigl(\dout{v}\bigr)^2-\bigl(\din{v}\bigr)^2\Bigr)
= 0,
\]
which rearranges to the desired identity.
\end{proof}

Since every orientation of $K_n$ gives rise to a symmetric graph, Corollary~\ref{cor:sum-of-out-deg-squares} recovers the classic identity $\sum_v (\dout{v})^2 = \sum_v (\din{v})^2$ for tournaments (Putnam Competition 1965, B2).

\begin{rmk} The proof of Theorem~\ref{thm:I_r-balance} extends naturally to more general contents. Specifically, one may replace the contents $(r,1^{n-r})$ and $(1^{n-r},r)$ by 
\[
(a_1,a_2,\dots,a_t,1^{\,n-a_1-\cdots-a_t})
\qquad\text{and}\qquad
(1^{\,n-a_1-\cdots-a_t},a_1,a_2,\dots,a_t),
\]
where $a_1,\dots,a_t$ are positive integers. Let $\mathcal{I}_{a_1,\dots,a_t}(\G)$ denote the collection of ordered $t$-tuples $(A_1,\dots,A_t)$ such that $A_1,\dots,A_t\subseteq V(\G)$ are pairwise disjoint independent sets with $|A_i|=a_i$ for all $i\in\{1,\dots,t\}$. Then for any symmetric graph $\G$, a similar counting argument and pairing of colorings show
\[
\sum_{(A_1,\dots,A_t)\in \mathcal{I}_{a_1,\dots,a_t}(\G)} \sum_{v\in A_1\cup\cdots\cup A_t} \diffdeg(v) \; = \; 0.
\]
\end{rmk}

\subsection{Balance conditions}\label{sub:hierarchy}

As with any necessary condition, it is natural to ask about the utility of Theorem~\ref{thm:I_r-balance}, especially as $r$ grows. In this subsection, we show that each new balance condition adds information not captured by the preceding ones.

\begin{defn}
We say that a graph $\G$ has \emph{property $B_r$} if
\[
\sum_{S\in \I_r(\G)} \ \sum_{v\in S} \diffdeg(v) \, = \, 0.
\]
\end{defn}

 Every symmetric graph satisfies $B_r$ for each $r\geq 1$, by Theorem~\ref{thm:I_r-balance} when $r\leq n-1$,
 and trivially when $r\geq n$. The next result shows that these conditions form a strict hierarchy.

\begin{thm}\label{thm:hierarchy}
For every $r\ge 1$, there exists a connected graph $\G_r$ that satisfies $B_1,\dots,B_r$ but fails $B_{r+1}$.
\end{thm}

The rest of this subsection is devoted to proving this theorem.  We begin by reformulating the condition $B_r$. 

\begin{lem}\label{lem:reformulate}
Let $\G$ be a graph and $k\ge 1$.
For each vertex $v$, let
\[
\iota_k(v)\colonequals |\{S\in \I_k(\G): v\in S\}|
\]
be the number of independent $k$-sets containing $v$ (in the underlying undirected graph $G$).
Then
\begin{equation}\label{eq:satisfies_B}
\G \text{ satisfies } B_k
\quad\Longleftrightarrow\quad
\sum_{v\in V(\G)} \diffdeg(v)\,\iota_k(v)=0.
\end{equation}
\end{lem}
 
\begin{proof}
Swapping the order of summation, we have
\[
\sum_{S\in \I_k(\G)} \sum_{v\in S}\diffdeg(v)
=
\sum_{v\in V(\G)} \diffdeg(v)\,|\{S\in \I_k(\G): v\in S\}|
=
\sum_{v\in V(\G)} \diffdeg(v)\,\iota_k(v).
\]
Thus, $B_k$ holds if and only if this last sum is $0$.
\end{proof}

Towards the proof of Theorem~\ref{thm:hierarchy}, we construct a particular oriented graph. Let $P_k$ denote the undirected path with $k$ vertices. For $r\geq 2$, let $\G_r$ be the orientation of $P_{2r+1}$ given by
\[
1 \to 2 \to \cdots \to r \to (r+1)
\leftarrow (r+2)\to (r+3)\to \cdots \to (2r+1).
\]

We have
\[
\diffdeg(1)=1,\qquad \diffdeg(2r+1)=-1,\qquad \diffdeg(r+1)=-2,\qquad \diffdeg(r+2)=2,
\]
and $\diffdeg(v)=0$ for every other vertex. Observe that $\iota_k(1) = \iota_k(2r+1)$ since each equals the number of independent $(k-1)$-sets in $P_{2r-1}$.

Consequently, \eqref{eq:satisfies_B} reduces to
\begin{equation}\label{eq:Bk_reduced}
\G_r \text{ satisfies } B_k
\quad\Longleftrightarrow\quad
\iota_k(r+1)=\iota_k(r+2).
\end{equation}

We now review independence polynomials for paths. For an undirected graph $H$, let
\[
\Ind(H;x)\colonequals \sum_{t\ge 0} |\mathcal{I}_{t}(H)|\,x^t
\]
be its \emph{independence polynomial}, where $\mathcal{I}_{t}(H)$ is the set of all independent sets of size $t$ in $H$.

By considering whether an independent set uses the last vertex, we obtain
\begin{equation}\label{eq:Ind_recurrence}
\Ind(P_n;x) = \Ind(P_{n-1};x) + x\,\Ind(P_{n-2};x)
\qquad(n\ge 2),
\end{equation}
with initial conditions $\Ind(P_0;x)=1$ and $\Ind(P_1;x)=1+x$.

Next, we relate $\iota_k(r+1)$ and $\iota_k(r+2)$ to independence polynomials. For a vertex $v$, if we delete $v$ and its neighbors, then choosing an independent $k$-set containing $v$ is the same as choosing an independent $(k-1)$-set in the remaining graph. This reasoning leads to the following lemma.

\begin{lem}\label{lem:Nk_polys}
Let $r\geq 2$. For $1\le k\le r+1$,
\begin{align*}
\iota_k(r+1) &= [x^{k-1}]\ \Ind(P_{r-1};x)^2,\\
\iota_k(r+2) &= [x^{k-1}]\ \Ind(P_{r};x)\,\Ind(P_{r-2};x),
\end{align*}
where $[x^{m}]F(x)$ denotes the coefficient of $x^m$ in $F(x)$.
\end{lem}

The following two lemmas derive a threshold at $k=r+1$.

\begin{lem}\label{lem:key_identity}
For every integer $r\ge 2$,
\[
\Ind(P_{r-1};x)^2 \;-\; \Ind(P_r;x)\,\Ind(P_{r-2};x)
\;=\;
(-1)^r x^r.
\]
\end{lem}

\begin{proof}
Let $Q_n\colonequals\Ind(P_n;x)$. For each $r\geq 2$, define
\[
A_r\colonequals Q_{r-1}^2-Q_rQ_{r-2}.
\]
The recurrence \eqref{eq:Ind_recurrence} gives, for each $n\geq 2$,
\begin{equation}\label{eqn:q_recurrence}
Q_n=Q_{n-1}+xQ_{n-2},
\qquad
Q_0=1,
\qquad
Q_1=1+x.
\end{equation}
Since $Q_2=1+2x$, we have
\[
A_2=Q_1^2-Q_2Q_0=x^2.
\]
For $r\geq 3$, the recurrence in \eqref{eqn:q_recurrence} gives
\begin{align*}
A_r
&=Q_{r-1}^2-(Q_{r-1}+xQ_{r-2})Q_{r-2}\\
&=Q_{r-1}(Q_{r-1}-Q_{r-2})-xQ_{r-2}^2\\
&=xQ_{r-1}Q_{r-3}-xQ_{r-2}^2 \\
&=-xA_{r-1}.
\end{align*}
It follows that
\[
A_r=(-x)^{r-2}A_2=(-1)^r x^r,
\]
as required.
\end{proof}

\begin{lem}\label{lem:coeff_compare}
Let $r\ge 2$.
For each $k$ with $1\le k\le r$, we have $\iota_k(r+1)=\iota_k(r+2)$.
Moreover, for $k=r+1$ we have $\iota_{r+1}(r+1)\ne \iota_{r+1}(r+2)$.
\end{lem}

\begin{proof}
By Lemma~\ref{lem:Nk_polys}, the quantities $\iota_k(r+1)$ and $\iota_k(r+2)$ are coefficients of 
\[
\Ind(P_{r-1};x)^2
\quad\text{and}\quad
\Ind(P_r;x)\Ind(P_{r-2};x),
\]
respectively. Lemma~\ref{lem:key_identity} says their difference is exactly $(-1)^r x^r$.

If $1\le k\le r$, then $k-1\le r-1$, so the coefficient of $x^{k-1}$ in $(-1)^r x^r$ is $0$.
Hence the coefficients of $x^{k-1}$ in the two polynomials agree, i.e.\ $\iota_k(r+1)=\iota_k(r+2)$.

If $k=r+1$, then $k-1=r$, and the coefficient of $x^r$ in $(-1)^r x^r$ is $(-1)^r\ne 0$.
Therefore, the coefficients differ, i.e.\ $\iota_{r+1}(r+1)\ne \iota_{r+1}(r+2)$.
\end{proof}

We now prove the main result of this subsection. 

\begin{proof}[Proof of Theorem~\ref{thm:hierarchy}]
For $r=1$, take
\[
\G_1=1\to2\leftarrow 3.
\]
The graph $\G_1$ satisfies $B_1$ by the Handshake Lemma but fails $B_2$:
its only independent $2$-set is $\{1,3\}$, whose total outdegree is $2$
and total indegree is $0$.

Now assume that $r\geq2$, and let $\G_r$ be the oriented path constructed
above. Fix $k\ge 1$. By \eqref{eq:Bk_reduced}, $\G_r$ satisfies $B_k$ if and only if $\iota_k(r+1)=\iota_k(r+2)$.
Lemma~\ref{lem:coeff_compare} gives $\iota_k(r+1)=\iota_k(r+2)$ for every $k\le r$, so $\G_r$ satisfies $B_1,B_2,\dots,B_r$. On the other hand, Lemma~\ref{lem:coeff_compare} also gives $\iota_{r+1}(r+1)\ne \iota_{r+1}(r+2)$, so $\G_r$ does not satisfy $B_{r+1}$. 
\end{proof}

\subsection{Counting ascents in two different ways}\label{subsec:ascent_counting}

In this subsection, we prove the following identity for an arbitrary graph $\G$. In particular, Proposition~\ref{prop:local-global} shows that Theorem~\ref{thm:stars} and Theorem~\ref{thm:I_r-balance} encode the same necessary conditions for symmetry.

\begin{prop}\label{prop:local-global} Let $\G$ be a graph on $n$ vertices, and let $1 \leq r \leq n-1$. Using the notation from Subsection~\ref{subsec:general_stars}, we have
\begin{equation}\label{eq:local-global}
   \sum_{i+j\leq r}(i-j)\sum_{U\in S(i,j)}\ind{r-i-j}(U) \ = \ - \sum_{R\in\Ir(\G)} 
    \sum_{v \in R} \diffdeg(v) \, .
\end{equation}
\end{prop}

\begin{proof} 
We expand $\cqf$ in the basis $\{M_\alpha\}$, where $\alpha$ ranges over the compositions of $n$. For $1\le i\le n-r+1$, let $f_i(q)$ denote the coefficient of $M_{(1^{i-1},r,1^{n-r-i+1})}$. Thus, $f_i'(1)$ is the total number of ascents over all colorings in which color $i$ is used exactly $r$ times and every other color is used exactly once.

The proof of Theorem~\ref{thm:stars} counts the total change in the number of ascents arising from swapping the repeated color $1$ with $2$. The argument only relies on enumerating colorings, and therefore yields, for an arbitrary graph $\G$,
\begin{equation}\label{eq:swap-1-2}
f_2'(1) - f_1'(1) = (n-r-1)! \sum_{i+j\leq r}(i-j)\sum_{U\in S(i,j)}\ind{r-i-j}(U).
\end{equation}
The same argument applies to any two consecutive colors $k$ and $k+1$, where we swap the repeated color $k$ with $k+1$.

Hence, for each $k=1,\dots,n-r$,
\[
f'_{k+1}(1)-f'_k(1)=(n-r-1)!\sum_{i+j\le r}(i-j)\sum_{U\in S(i,j)}\ind{r-i-j}(U).
\] 
Summing over $k=1,\dots,n-r$ yields
\begin{equation}\label{eq:telescoping}
f'_{n-r+1}(1) - f'_1(1) = (n-r)! \sum_{i+j\leq r}(i-j)\sum_{U\in S(i,j)}\ind{r-i-j}(U).
\end{equation}
Next, the proof of Theorem~\ref{thm:I_r-balance} gives
\begin{equation}\label{eq:global-change}
f'_1(1)-f'_{n-r+1}(1) = (n-r)!\sum_{R\in\Ir(\G)} 
\sum_{v \in R} \diffdeg(v) \, .
\end{equation} 
Comparing \eqref{eq:global-change} and \eqref{eq:telescoping}, and canceling the common factor $(n-r)!$, yields \eqref{eq:local-global}.
\end{proof}

\section*{Acknowledgments}

Computations were performed using SageMath \cite{sagemath} on computing infrastructure supported by the National Science Foundation under Grant No.\ 1659397. The second and fourth authors were supported in part by the Natural Sciences and Engineering Research Council of Canada. Part of this work was performed while the third author was on sabbatical at Queen Mary University of London, and he thanks the School of Mathematical Sciences for its hospitality.

\smallskip
\noindent\textbf{Use of AI tools.} We began this project in December 2024, and no AI tools were used to obtain any of our results before December 1, 2026. On that date, ChatGPT 6-Astra provided a proof of Theorem~\ref{thm:source-sink}, including both the statements and the proofs of Lemmas~\ref{lem:positive-sum} and~\ref{lem:maximizing-orientation}. Using these results, Claude Fable 5.2 produced the statements and proofs of Theorem~\ref{thm:source-sink-scc} and of its consequence, Corollary~\ref{cor:root}. With Theorem~\ref{thm:source-sink-scc} available, ChatGPT 6-Astra supplied a proof of Theorem~\ref{thm:directed-unicyclic}. We added context to these results and revised their proofs to make them easier to follow, while checking every assertion along the way. These arguments build on the expansion in Theorem~\ref{thm:poset-expansion}, which we derived from earlier work without the use of AI. All other original results in this paper are our own. We also used AI tools to help generate the TikZ figures.

\bibliographystyle{alpha}
\bibliography{biblio}

\end{document}